\documentclass[reqno]{amsart}

\usepackage{amsmath,amssymb,amsthm,amsfonts,enumerate, enumitem}
\usepackage[hypertexnames=false,colorlinks=true,linkcolor=blue,citecolor=blue,urlcolor=blue]{hyperref}
\usepackage{cleveref}

\usepackage{dsfont}
\usepackage[all]{xy}
\usepackage[T1]{fontenc}
\usepackage{tikz}
\usepackage{pgfplots}
\pgfplotsset{compat=1.15}
\usepackage{mathrsfs}
\usetikzlibrary{arrows}

\theoremstyle{plain}

\newtheorem{thrm}{Theorem}[section]

\newtheorem{cor}[thrm]{Corollary}
\AtBeginEnvironment{cor}{\crefalias{thrm}{cor}}

\newtheorem{prop}[thrm]{Proposition}
\AtBeginEnvironment{prop}{\crefalias{thrm}{prop}}

\newtheorem{lem}[thrm]{Lemma}
\AtBeginEnvironment{lem}{\crefalias{thrm}{lem}}

\AtBeginEnvironment{conj}{\crefalias{thrm}{conj}}

\AtBeginEnvironment{quest}{\crefalias{thrm}{quest}}

\theoremstyle{definition}
\newtheorem{defn}[thrm]{Definition}
\AtBeginEnvironment{defn}{\crefalias{thrm}{defn}}

\newtheorem{rem}[thrm]{Remark}
\AtBeginEnvironment{rem}{\crefalias{thrm}{rem}}

\newtheorem{exm}[thrm]{Example}
\AtBeginEnvironment{exm}{\crefalias{thrm}{exm}}

\crefrangeformat{equation}{#3(#1)#4--#5(#2)#6}

\crefname{thrm}{Theorem}{Theorems}
\crefname{lem}{Lemma}{Lemmas}
\crefname{cor}{Corollary}{Corollaries}
\crefname{prop}{Proposition}{Propositions}
\crefname{defn}{Definition}{Definitions}
\crefname{exm}{Example}{Examples}
\crefname{rem}{Remark}{Remarks}
\crefname{conj}{Conjecture}{Conjectures}
\crefname{quest}{Question}{Questions}
\crefname{section}{Section}{Sections}
\crefname{equation}{\unskip}{\unskip}
\crefname{enumi}{\unskip}{\unskip}
\crefname{subsection}{Subsection}{Subsections}

\DeclareMathOperator{\Aut}{Aut}

\DeclareMathOperator{\Inn}{Inn}
\DeclareMathOperator{\Der}{Der}
\DeclareMathOperator{\IDer}{IDer}
\DeclareMathOperator{\Span}{span}

\DeclareMathOperator{\Max}{Max}
\DeclareMathOperator{\Min}{Min}

\DeclareMathOperator{\len}{len}

\newcommand{\af}{\alpha}
\newcommand{\bt}{\beta}

\newcommand{\gm}{\gamma}
\newcommand{\vf}{\varphi}

\newcommand{\dl}{\delta}
\newcommand{\Dl}{\Delta}

\newcommand{\om}{\omega}

\newcommand{\sg}{\sigma}
\newcommand{\kp}{\kappa}

\newcommand{\I}{\mathcal{I}}
\newcommand{\D}{\mathcal{D}}
\newcommand{\Rr}{\mathsf{R}}
\newcommand{\Ll}{\mathsf{L}}
\newcommand{\B}{\mathcal{B}}
\newcommand{\K}{\mathcal{K}}

\newcommand{\m}{{}^{-1}}
\newcommand{\sst}{\subseteq}

\newcommand{\wtl}{\widetilde}
\newcommand{\wht}{\widehat}

\newcommand{\sm}[4]{\left[\begin{smallmatrix}#1 & #2\\#3 & #4\end{smallmatrix}\right]}
\newcommand{\ld}{\lessdot}
\newcommand{\gd}{\gtrdot}

\newcommand{\id}{\mathrm{id}}
\renewcommand{\iff}{\Leftrightarrow}

\newcommand{\x}{\overline{x}}
\newcommand{\y}{\overline{y}}
\newcommand{\z}{\overline{z}}
\newcommand{\w}{\overline{w}}

\newcommand{\ad}{\mathrm{ad}}

\begin{document}
	
	\title[Hyper incidence algebras]{Hyper incidence algebras}
	
	\author{Mykola Khrypchenko}
	\address{Departamento de Matem\'atica, Universidade Federal de Santa Catarina,  Campus Trindade, Florian\'opolis, SC, CEP: 88040--900, Brazil}
	\email{nskhripchenko@gmail.com}
	%\email[Corresponding author]{nskhripchenko@gmail.com}
	
	\author{Elkin Oveimar Quintero Vanegas}    	
    \address{Departamento de Matem\'atica, Universidade Federal do Amazonas, Manaus, AM, Brazil and Instituto de Matem\'atica e Estat\'istica, Universidade Federal de Uberlândia, Uberlândia, MG, Brazil}
    \email{eoquinterov@ufam.edu.br}
	
	
	\begin{abstract}
		We investigate structural properties of hyper incidence
		algebras, an associative higher-dimensional generalization of the
		classical incidence algebra. We first describe their units and
		idempotents, obtaining analogues of classical results for incidence
		algebras. We then characterize derivations and automorphisms of hyper incidence algebras of order three. In the case where every interval of the poset is a chain, our descriptions yield explicit direct-sum and direct-product decompositions of the spaces of additive derivations and groups of multiplicative automorphisms, respectively. 
	\end{abstract}
	
	\maketitle
	
	\tableofcontents
	
	\section*{Introduction}
	
	Given a locally finite partially ordered set (poset) $X$ and an associative commutative unital ring $R$, the incidence algebra $I(X,R)$ of $X$ over $R$ is the $R$-module of maps defined on the set of comparable pairs of elements of $X$, endowed with the convolution product. Since their introduction, incidence algebras have played an important role in enumerative combinatorics~\cite{Rota64,Doubilet-Rota-Stanley72} and have been extensively investigated from an algebraic point of view; see, for instance, \cite{SpDo,Stanley}. Their structural properties, including the descriptions of units~\cite{SpDo}, idempotents~\cite{Khripchenko-Novikov09}, derivations~\cite{Baclawski72,SpDo,Kh-der}, and automorphisms~\cite{Baclawski72,Kopp,Sp,Drozd-Kolesnik07,SpDo,Kh-aut}, are particularly well understood. 
	
	A natural question is whether the incidence algebra construction
	admits higher-dimensional generalizations that retain its essential
	algebraic features. One approach in this direction is provided by the $n$-th partial flag incidence algebras introduced by Wakefield
	\cite{Wakefield16} and subsequently investigated by Khrypchenko
	\cite{Khr2021,Khr12}. These algebras generalize the classical
	construction by considering functions on the set of so-called
	$n$-flags in a poset. Although they provide a natural higher-dimensional
	framework, their multiplication is, in general, non-associative.
	This substantially limits the extent to which the classical structural theory
	can be transferred. In particular, for finite $X$ and $n\ge 3$, the $n$-th partial flag incidence algebras have only trivial derivations and, whenever the coefficient ring is indecomposable, only the automorphisms induced by poset automorphisms.
	
	A different approach was recently proposed by E. Quintero Vanegas
	in \cite{HypMat}, where a higher-dimensional generalization of
	incidence algebras, called \emph{hyper incidence algebras}, was
	introduced. In contrast with the partial flag construction, hyper
	incidence algebras are associative. This makes them
	particularly suitable for extending the classical theory of incidence
	algebras. Indeed, as we show in the present paper, they retain several
	of the fundamental structural properties of ordinary incidence
	algebras. In particular, their units and idempotents admit descriptions
	analogous to those in the classical setting, while their derivations
	and automorphisms can be studied through decompositions and
	parametrizations that reflect the structure of the underlying poset.
	
		The paper is organized as follows. In \cref{sec-prelim}, we fix the conventions on rings and posets and recall the definition of the hyper incidence ring $\I^d(X,R)$ of order $d$ from~\cite{HypMat}. The construction generalizes the ordinary incidence algebra by replacing comparable pairs with nondecreasing tuples of a fixed length, and the multiplication is given by a higher-dimensional convolution formula which, as proved in~\cite{HypMat}, is associative.
	
	In \cref{sec-notable}, we introduce the tools used throughout the paper: the natural basis $\{e_{\x}\}$ together with its multiplication table, the idempotents $e_x$, the subring $\D^d(X,R)$ of diagonal elements and the ring homomorphisms $f\mapsto f(x,\dots,x)$ and $f\mapsto f_\D$. We also describe products with diagonal elements (\cref{gf-and-fd-for-d-in-D^d}), which will be used repeatedly in the subsequent sections.
	
	In \cref{sec-units}, we investigate the units of hyper incidence rings over an arbitrary ring $R$. Recall that, for the classical incidence algebra, an element is invertible precisely when all its diagonal values are invertible in the coefficient ring~\cite{SpDo}; the corresponding description of the Jacobson radical is also well known~\cite{SpDo,Khripchenko-Novikov09}. We establish the analogous one-sided and two-sided invertibility criteria for hyper incidence rings of arbitrary order $d$, together with a description of their Jacobson radical; see \cref{inv-elem-of-I^n,J(I^d(X_R))-descr}.
	
	In \cref{sec-idempotents}, we turn to idempotents. In the classical theory, every idempotent of an incidence algebra is conjugate to a diagonal one~\cite{Khripchenko-Novikov09}. The same holds for hyper incidence rings; see \cref{f-idemp<=>f-conj-to-diag-idemp}. We then describe the primitive idempotents (\cref{prim-idemp-in-Inc^3}) and use them to obtain a reconstruction result for the underlying poset: if the coefficient rings are non-zero and have no idempotents other than $0$ and $1$, then an isomorphism between two hyper incidence rings implies an isomorphism between their underlying posets; see \cref{I^3(X_R)-cong-I^3(Y_S)=>X-cong-Y}. This generalizes the isomorphism theorem for classical incidence algebras~\cite{St,Voss80,SpDo,Khripchenko-Novikov09}.
	
	\cref{sec-derivations} is devoted to derivations; here $R$ is commutative. It is well known that the derivations of classical incidence algebras decompose into inner derivations and additive derivations~\cite{Baclawski72,SpDo,Kh-der}. In \cref{sec-Der(I^d)}, we establish the corresponding decomposition for hyper incidence algebras of arbitrary order:
	$$
	\Der(\I^d(X,R))=\IDer(\I^d(X,R))+\wtl\Der(\I^d(X,R)),
	$$
	where the second summand consists of the derivations vanishing on the idempotents $e_x$ (in analogy with the classical case, such derivations are called additive); see \cref{Der=IDer+wtl-Der}. We also describe the intersection of the two summands; see \cref{inter-IDER-and-wtl-Der}.
	
	In \cref{sec-wtl-Der(I^3)}, we focus on the case $d=3$ and a finite poset $X$. We introduce the block submodules $\B_{xy}$ and their weight-zero submodules $\K_{xy}$ associated with pairs $x\le y$ in $X$, together with the $R$-module maps $\Rr_z$ and $\Ll_x$ between them, and we describe the product of two blocks (\cref{lem:blocks}). Distinguishing ordinary pairs from isolated covers, we characterize the additive derivations in terms of three parameters: an additive map on ordinary pairs, a map on ordinary triples with values in the corresponding submodules $\K_{xz}$, and a family of $2\times 2$ matrices indexed by the isolated covers; see \cref{cor:der-param}. In \cref{sec-Der-chains}, we assume that every interval $[x,y]$ of $X$ is a chain. Under this hypothesis, the parameters can be chosen independently on the covers, and we obtain an explicit decomposition of the $R$-module $\wtl\Der(\I^3(X,R))$ as a direct sum of copies of $M_2(R)$ and of its submodule $B_2(R)$; see \cref{wtl-Der(Inc^3)-decomp}.
	
	In \cref{sec-automorphisms}, we study automorphisms, again over a commutative ring $R$. Recall that, for classical incidence algebras, automorphisms are generated by inner automorphisms, automorphisms induced by order automorphisms of the poset, and multiplicative automorphisms~\cite{Baclawski72,SpDo,Kh-aut}. In \cref{sec-Aut(I^d)}, we prove that, if $R$ is indecomposable, a similar decomposition holds for hyper incidence algebras of arbitrary order $d$; see \cref{Aut=Inn.Aut(X).wtl-Aut}. In \cref{sec-wtl-Aut(I^3)}, for $d=3$ and a finite poset $X$, we parametrize the group $\wtl\Aut(\I^3(X,R))$ of multiplicative automorphisms by triples consisting of a multiplicative map on ordinary pairs, a map on ordinary triples with values in the submodules $\K_{xz}$, and a family of invertible $2\times 2$ matrices indexed by the isolated covers; see \cref{cor:aut-param}. When every interval of $X$ is a chain, this parametrization yields a direct-product decomposition of $\wtl\Aut(\I^3(X,R))$ into copies of $\mathrm{GL}_2(R)$ and of the group of units $B_2(R)^*$; see \cref{sec-Aut-chains} and \cref{wtl-Aut(Inc^3)-decomp}. 
	%Note that, unlike the automorphism case, this decomposition does not respect composition, since the composite of two derivations need not be a derivation; so for derivations the decomposition is one of $R$-modules only.
	
	Finally, \cref{sec-examples} presents examples illustrating the preceding results: finite chains, posets of length one, two posets with four elements all of whose intervals are chains, and the diamond poset. These examples show explicitly how the algebraic structure depends on the combinatorial properties of the underlying poset.

	\section{Preliminaries}\label{sec-prelim}
	
	\subsection{Rings and modules}
	The word ``ring'' in this paper will mean an associative (not necessarily commutative) unital ring. Recall that a non-zero \textit{commutative} ring is indecomposable if and only if its only idempotents are $0$ and $1$. 
	
	For an $R$-module $M$ and a subset $S\sst M$, we denote by $\Span_R S$ the $R$-submodule of $M$ generated by $S$.
	
	\subsection{Posets}
	Let $(X,\le)$ be a poset. Given $x,y\in X$, the \textit{interval} between $x$ and $y$ is $[x,y]:=\{z\in X\mid x\leq z\leq y\}$. We say that $X$ is \textit{locally finite}, if $[x,y]$ is a finite set for all $x\le y$. A nonempty subset $C\sst X$ is a \textit{chain}, if any two elements $x,y\in C$ are comparable. A chain $C\sst X$ is \textit{maximal}, if there is no chain properly containing $C$. The \textit{length} of a chain $C\sst X$ is $\len(C):=|C|-1$. The \textit{length} of a poset $X$ is 
	\begin{align*}
		\len(X):=\max\{\len(C)\mid C\text{ is a chain in }X\}.
	\end{align*}
	For $x\le y$, define 
	\begin{align*}
		\len(x,y):=\len([x,y]).
	\end{align*}
	Given $x,y\in X$, we say that $y$ \textit{covers} $x$ (or $x$ \textit{is covered} by $y$) and write $y\gd x$ (or $x\ld y$), if $\len(x,y)=1$. A \textit{cover} is a pair $(x,y)\in X^2$ with $x\ld y$. Denote by $X^2_\ld$ the set of covers in $X$. Let $\Min(X)$ (resp. $\Max(X)$) denote the set of minimal (resp. maximal) elements of $X$.
	
	A map $\vf:X\to Y$ between two posets is \textit{order-preserving} if $x\le y$ in $X$ implies $\vf(x)\le \vf(y)$ in $Y$. An \textit{order isomorphism} $\vf:X\to Y$ is an order-preserving bijection whose inverse is also order-preserving. An order \textit{automorphism} of a poset $X$ is an order isomorphism $X\to X$.
	
	For any integer $t>0$, define the set $X_\le^t$ as
	\[
	X_\le^t=\{(x_1,x_2,\dots, x_t)\in X^t\mid x_1\le x_2\le\dots\le x_t\}.
	\]
	Given $1\le i\le j$, we use the following short notation for a tuple of elements of $X$:
	\begin{align*}
		\x_i^j:=(x_i,x_{i+1},\dots,x_j)\in X^{j-i+1}_\le.
	\end{align*}
	Whenever an integer $d>0$ is fixed, by $\x$ we mean $\x_1^d$.
	
	\subsection{Hyper incidence algebras}
	Let $d\ge 2$ be an integer, $(X,\le)$ a locally finite poset and $R$ a ring. Recall from~\cite{HypMat} that the \textit{hyper incidence ring} of order $d$ of $X$ over $R$ is the additive group $\I^d(X,R)$ of maps $f:X^d_\le\to R$, where the product of $f,g\in \I^d(X,R)$ is defined at $\x=(x_1,\dots,x_d)\in X^d_\le$ by the formula:
	\begin{align}
		(fg)(\x)&=\sum_{1\le s<d,\ y_d=z_1}f(\x_1^s,\y_{s+1}^d)g(\z_1^s,\x_{s+1}^d)\label{(fg)(x)-sum-1}\\
		&\quad-\sum_{1\le s<d-1}
		f(\x_1^s,\y_{s+1}^{d-1},x_{s+1})g(x_{s+1},\z_2^{s+1},\x_{s+2}^d).\label{(fg)(x)-sum-2}
	\end{align}
	Here the sum \cref{(fg)(x)-sum-1} is taken over all $1\le s<d$ and all tuples $\y_{s+1}^d\in X_\le^{d-s}$ and $\z_1^s\in X_\le^s$ such that $y_d = z_1$, $(\x_1^s,\y_{s+1}^d)\in X^d_\le$ and $(\z_1^s,\x_{s+1}^d)\in X_\le^d$, while the sum \cref{(fg)(x)-sum-2} is taken over all $1\le s<d-1$ and all tuples $\y_{s+1}^{d-1}\in X_\le^{d-s-1}$ and $\z_2^{s+1}\in X_\le^s$ such that $(\x_1^s,\y_{s+1}^{d-1},x_{s+1})\in X^d_\le$ and $(x_{s+1},\z_2^{s+1},\x_{s+2}^d)\in X_\le^d$. The sums are finite, because the entries of all the tuples belong to the interval $[x_1,x_d]$, which is finite since $X$ is locally finite.
	
	The ring $\I^d(X,R)$ is associative~\cite{HypMat}, and the element $\dl\in\I^d(X,R)$ such that for all $\x=(x_1,\dots,x_d)$:
	\begin{align*}
		\dl(\x)=
		\begin{cases}
			1, & x_1=x_d,\\
			0, & \text{otherwise},
		\end{cases}
	\end{align*}
	is the identity of $\I^d(X,R)$ (for example, see \cref{gf-and-fd-for-d-in-D^d} below).
	Whenever $R$ is commutative, the ring $\I^d(X,R)$ is naturally an $R$-algebra, called the \textit{hyper incidence algebra} of order $d$ of $X$ over $R$.

\section{Notable elements and useful formulas}\label{sec-notable}
	\subsection{The natural basis}	
		Given $\x\in X^d_\le$, define $e_{\x}\in\I^d(X,R)$ as follows:
	\begin{align*}
		e_{\x}(\y)=
		\begin{cases}
			1, & \text{if }\x=\y,\\
			0, & \text{otherwise}.
		\end{cases}
	\end{align*}
	If $X$ is finite, $\I^d(X,R)$ is a free $R$-module, and $\{e_{\x} \mid \x\in X^d_\le\}$ is a basis of $\I^d(X,R)$, called the \textit{natural basis}. We have
	\begin{align}
		\label{e_xyz.e_uvw=e_xyw-e_xzw+e_xvw-or-0}
		e_{\x} e_{\y}=
		\begin{cases}
			\sum_{1\le s<d}e_{(\x_1^s,\y_{s+1}^d)}  -\sum_{1\le s<d-1}e_{(\x_1^s,y_{1},\y_{s+2}^d)},& \text{if }x_d=y_1,\\
			0, & \text{otherwise}.
		\end{cases}
	\end{align}
	In particular, $e_x:=e_{(x,\dots,x)}$ is an idempotent of $\I^d(X,R)$.

	The following formal series notation will be useful: $\sum \af_{\x}e_{\x}$ with $\af_{\x}\in R$ will mean $f\in \I^d(X,R)$ such that 
	\begin{align*}
		f(\x)=\af_{\x}
	\end{align*} 
	for all $\x\in X_\leq^d$. Observe that, whenever $X$ is finite, this exactly means that $f$ coincides with the linear combination $\sum f(\x)e_{\x}$, where the sum is over all $\x\in X^d_\le$. We would like to extend this notation to formal sums where $\x$ runs through a subset $A\sst X^d_\le$. Namely, $\sum_{\x\in A} \af_{\x}e_{\x}$ will mean $f\in \I^d(X,R)$ such that
	\begin{align*}
		f(\x)=\begin{cases}
			\af_{\x}, & \text{if }\x\in A,\\
			0, & \text{otherwise}.
		\end{cases}
	\end{align*} 
	
	With this notation, we have
	\begin{align}\label{dl_x.f-and-f.dl_x}
		e_xf=\sum_{x_1=x}f(\x)e_{\x}\text{ and }
		fe_x=\sum_{x_d=x}f(\x)e_{\x}
	\end{align}
	for all $x\in X$ and $f\in \I^d(X,R)$.
	
	\subsection{The subalgebra $\D^d(X,R)$}
	We begin with the following easy fact.
	\begin{lem}\label{f-mapsto-f(x_..._x)-homo}
		For all $x\in X$, the map $f\mapsto f(x,\dots,x)$ is a ring homomorphism from $\I^d(X,R)$ onto $R$.
	\end{lem}
	\begin{proof}
		It is obvious that $f\mapsto f(x,\dots,x)$ is additive and maps $\dl$ to $1$. Let $\x=(x,\dots,x)$. Then in \cref{(fg)(x)-sum-1,(fg)(x)-sum-2} we have $\y_{s+1}^d=\x_{s+1}^d$, $\z_1^s=\x_1^s$, $\y_{s+1}^{d-1}=\x_{s+1}^{d-1}$ and $\z_2^{s+1}=\x_2^{s+1}$, whence
		\begin{align*}
			(fg)(\x)=(d-1)f(\x)g(\x)-(d-2)f(\x)g(\x)=f(\x)g(\x).
		\end{align*}
	\end{proof}
	
	Following \cite{Khripchenko-Novikov09}, we say that $f\in \I^d(X,R)$ is \textit{diagonal}, if $f(\x)=0$, unless $x_1=x_d$ (note that $x_1=x_d\iff x_i=x_j$ for all $1\leq i,j\leq d$). Denote by $\D^d(X,R)$ the subset of diagonal elements of $\I^d(X,R)$. Given $f\in \I^d(X,R)$, the \textit{diagonal} of $f$ is $f_\D\in \D^d(X,R)$ given by
	\begin{align*}
		f_\D(\x)=
		\begin{cases}
			f(\x), & x_1=x_d,\\
			0, & \text{otherwise}.
		\end{cases}
	\end{align*}
	Obviously, $f=f_\D$ if and only if $f\in \D^d(X,R)$. 
	
	\begin{lem}\label{f-mapsto-f_D-homo}
		The map $f\mapsto f_\D$ is a ring endomorphism of $\I^d(X,R)$ whose image is $\D^d(X,R)$. In particular, $\D^d(X,R)$ is a subring of $\I^d(X,R)$.
	\end{lem}
	\begin{proof}
		It is obvious that $f\mapsto f_\D$ is additive and maps $\dl$ to $\dl$. Let $\x\in X^d_\le$. If $x_1=x_d$, then by \cref{f-mapsto-f(x_..._x)-homo} we have
		\begin{align*}
			(fg)_\D(\x)=(fg)(\x)=f(\x)g(\x)=f_\D(\x)g_\D(\x)=(f_\D g_\D)(\x).
		\end{align*}
		If $x_1\ne x_d$, then in \cref{(fg)(x)-sum-1} either $y_d\ne x_1$ or $z_1\ne x_d$ (as $y_d=z_1$); and in \cref{(fg)(x)-sum-2} either $x_{s+1}\ne x_1$ or $x_{s+1}\ne x_d$. Hence, $(f_\D g_\D)(\x)=0$, which coincides with $(fg)_\D(\x)$. Thus, $f\mapsto f_\D$ is multiplicative.
	\end{proof}
	
	\begin{lem}\label{gf-and-fd-for-d-in-D^d}
		Let $f\in \D^d(X,R)$ and $g\in \I^d(X,R)$. Then
		\begin{align}\label{fg(x_1^d)-and-gf(x_1^d)-for-diagonal-f}
			(fg)(\x)=f(x_1,\dots,x_1)g(\x)\text{ and }(gf)(\x)=g(\x)f(x_d,\dots,x_d).
		\end{align}
	\end{lem}
	\begin{proof}
		Fix $\x\in X^d_\le$. By \cref{dl_x.f-and-f.dl_x} we have $e_{x_1}f=\sum_{y_1=x_1}f(\y)e_{\y}=f(x_1,\dots,x_1)e_{x_1}$, where the last equality is due to the fact that $f\in\D^d(X,R)$. Hence, using \cref{dl_x.f-and-f.dl_x} again, we have
		\begin{align*}
			(fg)(\x)=(e_{x_1}fg)(\x)=f(x_1,\dots,x_1)(e_{x_1}g)(\x)=f(x_1,\dots,x_1)g(\x),
		\end{align*}
		proving the first equality of \cref{fg(x_1^d)-and-gf(x_1^d)-for-diagonal-f}. The second equality of \cref{fg(x_1^d)-and-gf(x_1^d)-for-diagonal-f} is proved similarly. 
	\end{proof}
	
	%%%%%%%%%%%%%%%%%%%%%%%%%%%%%%%%%%%%%%%%%%%
	\section{The units of the hyper incidence ring $\I^d(X,R)$}\label{sec-units}
	%%%%%%%%%%%%%%%%%%%%%%%%%%%%%%%%%%%%%%%%%%%
	
	\begin{thrm}\label{inv-elem-of-I^n}
		Let $X$ be a locally finite poset and $R$ a ring. An element $f\in \I^d(X,R)$ has a right (resp. left, two-sided) inverse if and only if $f(x,\dots,x)$ has a right (resp. left, two-sided) inverse in $R$ for all $x\in X$.
	\end{thrm}
	
	\begin{proof}
		The ``only if'' part follows from \cref{f-mapsto-f(x_..._x)-homo}. For the ``if'' part assume that $f(x,\dots,x)$ has a right (resp. left, two-sided) inverse in $R$. Without loss of generality we may suppose that $f(x,\dots,x)=1$ for all $x\in X$ (otherwise, multiply $f$ on the right (resp. left) by the diagonal element $\sum_{x\in X}u_xe_x$, where $u_x$ is a right (resp. left) inverse of $f(x,\dots,x)$, and use \cref{gf-and-fd-for-d-in-D^d}).
		
		The value of a right inverse $g$ of $f$ at $\x\in X^d_\le$ will be defined by induction on $L=\len(x_1,x_d)$. Firstly, if $L=0$, then $x_1=x_d$. Therefore, we set $g(\x)=1$. 
		
		Suppose that $g$ is defined at $\x\in X^d_\le$ with $\len(x_1,x_d)<L$ and take $\y\in X^d_\le$ such that $\len(y_1,y_d)=L>0$. We have
		\begin{align*}
			(fg)(\y)&=\sum_{t<d,\ w_d=z_1}f(\y_1^t,\w_{t+1}^d)g(\z_1^t,\y_{t+1}^d)-\sum_{t<d-1}f(\y_1^t,\w_{t+1}^{d-1},y_{t+1})g(y_{t+1},\z_2^{t+1},\y_{t+2}^d).
		\end{align*}
		
		Set $k=\max\{i\mid y_i=y_1\}$. Thus, 
		\begin{align}
			(fg)(\y)&=\sum_{t<k-1}f(\y_1^t,\w_{t+1}^d)g(\z_1^t,\y_{t+1}^d) +\sum_{w_i,z_j}f(\y_1^{k-1},\w_{k}^d)g(\z_1^{k-1},\y_{k}^d)\label{(fg)(y)-part-1-t<=k-1}\\
			&\quad +\sum_{w_i,z_j}f(\y_1^k,\w_{k+1}^d)g(\z_1^k,\y_{k+1}^d) +\sum_{k<t}f(\y_1^t,\w_{t+1}^d)g(\z_1^t,\y_{t+1}^d)\notag\\
			&\quad -\sum_{t<k-1}f(\y_1^t,\w_{t+1}^{d-1},y_{t+1})g(y_{t+1},\z_2^{t+1},\y_{t+2}^d)\label{(fg)(y)-part-2-t<k-1}\\
			&\quad -\sum_{w_i,z_j}f(\y_1^{k-1},\w_{k}^{d-1},y_{k})g(y_{k},\z_2^{k},\y_{k+1}^d)\label{(fg)(y)-part-2-t=k-1}\\
			&\quad -\sum_{k\leq t}f(\y_1^t,\w_{t+1}^{d-1},y_{t+1})g(y_{t+1},\z_2^{t+1},\y_{t+2}^d).\notag
		\end{align}
		Note that in \cref{(fg)(y)-part-1-t<=k-1,(fg)(y)-part-2-t<k-1} for any $i$ one has $w_i=z_i=y_k$, and in \cref{(fg)(y)-part-2-t=k-1} for any $i$ one has $w_i=y_k$. Therefore, maintaining the above order of summands, we have
		\begin{align*}
			(fg)(\y)&=(k-2)g(\y) +g(\y)\\
			&\quad + g(\y)+ \sum_{\exists i\  y_k<w_i}f(\y_1^k,\w_{k+1}^d)g(\z_1^k,\y_{k+1}^d) +\sum_{\exists i\  y_k<z_i}g(y_k,\z_2^k,\y_{k+1}^d)  \\
			&\quad+\sum_{k<t}f(\y_1^t,\w_{t+1}^d)g(\z_1^t,\y_{t+1}^d)\\
			&\quad-(k-2)g(\y)\\
			&\quad -g(\y)-\sum_{\exists i \ y_k<z_i}g(y_k,\z_2^{k},\y_{k+1}^d)\\
			&\quad -\sum_{k\leq t}f(\y_1^t,\w_{t+1}^{d-1},y_{t+1})g(y_{t+1},\z_2^{t+1},\y_{t+2}^d)\\
			&=g(\y)+\sum_{\exists i\  y_k<w_i}f(\y_1^k,\w_{k+1}^d)g(\z_1^k,\y_{k+1}^d) +\sum_{k<t}f(\y_1^t,\w_{t+1}^d)g(\z_1^t,\y_{t+1}^d)\\
			&\quad -\sum_{k\leq t}f(\y_1^t,\w_{t+1}^{d-1},y_{t+1})g(y_{t+1},\z_2^{t+1},\y_{t+2}^d).
		\end{align*}
		Hence, we set 
		\begin{align*}
			g(\y)&=-\sum_{\exists i\  y_k<w_i}f(\y_1^k,\w_{k+1}^d)g(\z_1^k,\y_{k+1}^d) -\sum_{k<t}f(\y_1^t,\w_{t+1}^d)g(\z_1^t,\y_{t+1}^d)\\
			&\quad +\sum_{k\leq t}f(\y_1^t,\w_{t+1}^{d-1},y_{t+1})g(y_{t+1},\z_2^{t+1},\y_{t+2}^d),
		\end{align*}
		where the right-hand side is defined by the induction hypothesis, because $\len(z_1,y_d)<L$ in the first two sums and $\len(y_{t+1},y_d)<L$ in the third sum.
		This completes the inductive step, so we have constructed $g$ which is a right inverse of $f$. 
		
		The proof that $f$ admits a left inverse if $f(x,\dots,x)$ does for all $x\in X$ is similar. Alternatively, it can be obtained as a corollary of the right invertibility of $f$ seen as an element of $\I^d(X,R)^{op}\cong \I^d(X^{op},R^{op})$, where $X^{op}$ is $X$ with the reversed order (the isomorphism maps $f\in\I^d(X,R)^{op}$ to $f^{op}\in\I^d(X^{op},R^{op})$, such that $f^{op}(x_1,\dots,x_d)=f(x_d,\dots,x_1)$).
	\end{proof}
	
	\begin{cor}\label{J(I^d(X_R))-descr}
		The Jacobson radical of $\I^d(X,R)$ consists of $f\in \I^d(X,R)$ such that $f(x,\dots,x)\in J(R)$ for all $x\in X$, where $J(R)$ is the Jacobson radical of $R$.
	\end{cor}
	\begin{proof}
		As in \cite[Corollary 2]{Khripchenko-Novikov09}, the result follows from \cite[\S6, Proposition 1]{Jacobson56}.
	\end{proof}

	%%%%%%%%%%%%%%%%%%%%%%%%%%%%%%%%%%%%%%%
	
	\section{The idempotents of the hyper incidence ring $\I^d(X,R)$}\label{sec-idempotents}
	%%%%%%%%%%%%%%%%%%%%%%%%%%%%%%%%%%%%%%%
	
	As another consequence of \cref{inv-elem-of-I^n} we get the following.
	\begin{cor}\label{f-idemp<=>f-conj-to-diag-idemp}
		An element $f\in \I^d(X,R)$ is an idempotent if and only if $f$ is conjugate to a diagonal idempotent, in which case it is conjugate to $f_\D$.
	\end{cor}
	
	\begin{proof}
		The proof goes along the lines of the proof of \cite[Theorem 3]{Khripchenko-Novikov09}.
	\end{proof}
	
	\begin{rem}\label{diag-idemp-uniqueness}
		Assume that any two conjugate idempotents in $R$ are equal (e.g. if all idempotents of $R$ are central). Then each idempotent of $\I^d(X,R)$ is conjugate to a \textit{unique} diagonal idempotent.
		
		Indeed, let $f$ and $g$ be diagonal idempotents of $\I^d(X,R)$ such that $f=hgh\m$ for some unit $h\in \I^d(X,R)$. By \cref{f-mapsto-f(x_..._x)-homo} we have
		\begin{align*}
			f(x,\dots,x)=h(x,\dots,x) g(x,\dots,x)h(x,\dots,x)\m,
		\end{align*}
		where $f(x,\dots,x)$ and $g(x,\dots,x)$ are idempotents of $R$. The assumption on $R$ implies $f(x,\dots,x)=g(x,\dots,x)$. Thus, $f=g$, as $f,g\in\D^d(X,R)$.
	\end{rem}
		
	\begin{lem}\label{dl_xf=fdl_x<=>f-diagonal}
		An element $f\in \I^d(X,R)$ commutes with $e_x$ for all $x\in X$ if and only if $f\in \D^d(X,R)$. 
	\end{lem}
	\begin{proof}
		By \cref{dl_x.f-and-f.dl_x} the equality $e_xf=fe_x$ implies $f(\x)=0$, whenever $x_1=x\ne x_d$ or $x_1\ne x=x_d$. If this holds for all $x\in X$, then clearly $f\in \D^d(X,R)$.
		
		The converse is obvious: if $f\in \D^d(X,R)$, then $e_xf=f(x,\dots,x)e_x=fe_x$ by \cref{dl_x.f-and-f.dl_x}.
	\end{proof}
	
	\begin{lem}\label{prim-idemp-in-Inc^3}
		Assume that the only idempotents of $R$ are $0$ and $1$. An element $f\in \I^d(X,R)$ is a primitive idempotent if and only if there exists a unique $x\in X$ such that $f$ is conjugate to $e_x$.
	\end{lem}
	
	\begin{proof}
		We first prove that $e_x$ is a primitive idempotent. Assume that $ge_x=g=e_xg$ for some idempotent $g\in \I^d(X,R)$. Then by \cref{dl_x.f-and-f.dl_x} for all $\x\in X_\le^d$ we have
		\begin{align*}
			g(\x)&=(e_xg)(\x)=(ge_x)(\x)=0, \text{ if }x_1\ne x\text{ or }x_d\ne x,
		\end{align*}
		whence 
		\begin{align*}
			g=\sum_{x_1=x=x_d}g(\x)e_{\x}=g(x,\dots,x)e_{(x,\dots,x)}=g(x,\dots,x)e_x.
		\end{align*}
		Since
		\begin{align*}
			g(x,\dots,x)e_x=g=g^2=(g(x,\dots,x)e_x)^2=g(x,\dots,x)^2e_x,
		\end{align*}
		and the only idempotents of $R$ are $0$ and $1$, we have $g(x,\dots,x)\in\{0,1\}$. Thus, $g\in\{0,e_x\}$, proving that $e_x$ is primitive. It follows that any conjugate of $e_x$ is also a primitive idempotent.
		
		Conversely, let $f\in \I^d(X,R)$ be a primitive idempotent of $\I^d(X,R)$. By \cref{f-idemp<=>f-conj-to-diag-idemp}, $f$ is conjugate to $f_\D$, which is therefore also a primitive idempotent. Note that for any $x\in X$, $f_\D(x,\dots,x)\in R$ is an idempotent, hence it belongs to $\{0,1\}$. Denote by $Y$ the set of $x\in X$ such that $f_\D(x,\dots,x)=1$. We affirm that $|Y|=1$.   
		Indeed, otherwise, we would have either $Y=\emptyset$ or $|Y|>1$. In the former case $f_\D=0$, contradicting the primitivity of $f_\D$. In the latter case $Y=Y_1\sqcup Y_2$ for some nonempty $Y_1,Y_2\sst Y$, so that $f_\D=f_1+f_2$, where $f_1,f_2\in \D^d(X,R)$ and
		\begin{align*}
			f_i(x,\dots,x)=
			\begin{cases}
				f_\D(x,\dots,x), & x\in Y_i,\\
				0, & \text{otherwise},
			\end{cases}
		\end{align*}
		for all $i\in\{1,2\}$ and $x\in X$. Since $f_1$ and $f_2$ are non-zero orthogonal idempotents, we would again get a contradiction with the primitivity of $f_\D$.
		
		Thus, $f_\D=e_x$ for some $x\in X$. The uniqueness of $x$ is due to \cref{diag-idemp-uniqueness}.
	\end{proof}
	
	\begin{thrm}\label{I^3(X_R)-cong-I^3(Y_S)=>X-cong-Y}
		Let $X$ and $Y$ be locally finite posets and $R$ and $S$ be non-zero rings whose only idempotents are $0$ and $1$. If $\I^d(X,R)\cong \I^d(Y,S)$ as rings, then $X\cong Y$.
	\end{thrm}
	
	\begin{proof}
		The proof is similar to that of \cite[Theorem 5]{Khripchenko-Novikov09}. Let $\Phi:\I^d(X,R)\to \I^d(Y,S)$ be a ring isomorphism. Given $x\in X$, the element $e_x$ is a primitive idempotent of $\I^d(X,R)$ by \cref{prim-idemp-in-Inc^3}. Then $\Phi(e_x)$ is a primitive idempotent of $\I^d(Y,S)$. By \cref{prim-idemp-in-Inc^3}, there exists a unique $y\in Y$ such that $\Phi(e_x)$ is conjugate to $e_y\in \I^d(Y,S)$. We therefore have a well-defined map $\vf:X\to Y$ sending $x$ to $y$. 
		
		The map $\vf$ is order-preserving. Indeed, observe from \cref{dl_x.f-and-f.dl_x} that for all $x,y\in X$ and $f\in \I^d(X,R)$ we have
		\begin{align}\label{dl_x.f.dl_y=sum-f(x_z_y)e_xzy}
			e_xfe_y=\sum_{x_1=x,\ x_d=y}f(\x)e_{\x}.
		\end{align}
		Denoting by $g$ and $h$ the units of $\I^d(Y,S)$ such that $\Phi(e_x)=ge_{\vf(x)}g\m$ and $\Phi(e_y)=he_{\vf(y)}h\m$, we have
		\begin{align*}
			x\le y&\iff e_x \I^d(X,R)e_y\ne \{0\}\iff \Phi(e_x) \Phi(\I^d(X,R))\Phi(e_y)\ne\{0\}\\
			&\iff ge_{\vf(x)}g\m \I^d(Y,S)he_{\vf(y)}h\m\ne\{0\}\\
			&\iff e_{\vf(x)} \I^d(Y,S) e_{\vf(y)}\ne\{0\}\iff\vf(x)\le\vf(y).
		\end{align*}
		
		Applying the same argument to $\Phi\m$, we get an order-preserving map $\psi:Y\to X$ such that for all $y\in Y$ the idempotent $\Phi\m(e_y)$ is conjugate to $e_{\psi(y)}$ in $\I^d(X,R)$. It follows that $e_y=\Phi(\Phi\m(e_y))$ is conjugate to $e_{\vf(\psi(y))}$ in $\I^d(Y,S)$. By the uniqueness part of \cref{prim-idemp-in-Inc^3}, we conclude that $\vf(\psi(y))=y$. Similarly, $\psi(\vf(x))=x$ for all $x\in X$. So, $\vf$ is a bijection and $\vf\m=\psi$. Thus, $\vf$ is an order isomorphism between $X$ and $Y$.
	\end{proof}
	
	%%%%%%%%%%%%%%%%%%%%%%%%%%%%%%%%%%%%%%%%%%%
	\section{The derivations of $\I^d(X,R)$}\label{sec-derivations}
	%%%%%%%%%%%%%%%%%%%%%%%%%%%%%%%%%%%%%%%%%%%
	
	In this section we assume that $R$ is commutative. Denote by $\Der(\I^d(X,R))$ the Lie algebra of $R$-linear derivations of $\I^d(X,R)$. Each $g\in \I^d(X,R)$ determines the \textit{inner} derivation $\ad_g$ of $\I^d(X,R)$ by means of $\ad_g(f)=gf-fg$ for all $f\in \I^d(X,R)$. The Lie ideal of inner derivations of $\I^d(X,R)$ will be denoted by $\IDer(\I^d(X,R))$. 
	
	\subsection{The decomposition of the Lie algebra $\Der(\I^d(X,R))$}\label{sec-Der(I^d)}
	
	\begin{lem}\label{reduce-d-to-d(e_x)=0}
		Let $\Dl\in\Der(\I^d(X,R))$. Then there is $g\in \I^d(X,R)$ such that 
		\begin{align}\label{d(e_x)=ad_g(e_x)}
			\Dl(e_x)=\ad_g(e_x)
		\end{align}
		for all $x\in X$.
	\end{lem}
	\begin{proof}
		Define
		\begin{align}\label{g=sum-d(e_x)(x_y_z)e_xyz}
			g=\sum_{\x\in X^d_\le}\Dl(e_{x_d})(\x)e_{\x}.
		\end{align}	
		Fix $x\in X$. For all $\x\in X_\le^d$ by \cref{dl_x.f-and-f.dl_x,g=sum-d(e_x)(x_y_z)e_xyz} we have
		\begin{align}\label{ge_x=d(e_x)e_x}
			ge_x&=\sum_{x_d=x}g(\x)e_{\x}=\sum_{x_d=x}\Dl(e_{x_d})(\x)e_{\x}=\sum_{x_d=x}\Dl(e_x)(\x)e_{\x}=\Dl(e_x)e_x.
		\end{align}
		Furthermore, by \cref{dl_x.f-and-f.dl_x,g=sum-d(e_x)(x_y_z)e_xyz} we have
		\begin{align}\label{e_xg=sum}
			e_xg=\sum_{x_1=x}\Dl(e_{x_d})(\x)e_{\x}.
		\end{align}
		If $x_1<x_d$, then $e_{x_1}\cdot e_{x_d}=0$, so
		\begin{align*}
			0=(\Dl(e_{x_1})e_{x_d}+e_{x_1}\Dl(e_{x_d}))(\x)=\Dl(e_{x_1})(\x)+\Dl(e_{x_d})(\x).
		\end{align*}
		If $x_1=x_d=x$, then it follows from $e_x^2=e_x$ that
		\begin{align*}
			\Dl(e_x)(x,\dots,x)=(\Dl(e_x)e_x+e_x\Dl(e_x))(x,\dots,x)=2\Dl(e_x)(x,\dots,x).
		\end{align*}
		Thus, in any case
		\begin{align}\label{d(e_x_1)(x_1^d)=-d(e_x_d)(x_1^d)}
			\Dl(e_{x_1})(\x)=-\Dl(e_{x_d})(\x).
		\end{align}
		Hence, by \cref{d(e_x_1)(x_1^d)=-d(e_x_d)(x_1^d),e_xg=sum,dl_x.f-and-f.dl_x} we have
		\begin{align}\label{e_xg=-d(e_x)e_x}
			e_xg=-\sum_{x_1=x}\Dl(e_{x_1})(\x)e_{\x}=-\sum_{x_1=x}\Dl(e_x)(\x)e_{\x}=-e_x\Dl(e_x).
		\end{align}
		Combining \cref{ge_x=d(e_x)e_x,e_xg=-d(e_x)e_x}, we conclude that
		\begin{align*}
			\ad_g(e_x)=ge_x-e_xg=\Dl(e_x)e_x+e_x\Dl(e_x)=\Dl(e_x^2)=\Dl(e_x),
		\end{align*}
		which proves \cref{d(e_x)=ad_g(e_x)}.
	\end{proof}
	
	Let us introduce the following $R$-submodule of $\Der(\I^d(X,R))$:
	\begin{align}\label{wtl-Der(I^d)-defn}
		\wtl\Der(\I^d(X,R))=\{\Dl\in\Der(\I^d(X,R))\mid \Dl(e_x)=0\text{ for all }x\in X\}.
	\end{align}
	In analogy with the classical case, the derivations from $\wtl\Der(\I^d(X,R))$ will be called \textit{additive}.
	The following theorem is an immediate consequence of \cref{reduce-d-to-d(e_x)=0}.
	\begin{thrm}\label{Der=IDer+wtl-Der}
		Let $X$ be a locally finite poset and $R$ a commutative ring. Then
		\begin{align}\label{Der(I^d)=IDer(I^d)+wtl-Der(I^d)}
			\Der(\I^d(X,R))&=\IDer(\I^d(X,R))+\wtl\Der(\I^d(X,R)).
		\end{align}
	\end{thrm}
	\begin{proof}
		Let $\Dl\in\Der(\I^d(X,R))$. By \cref{reduce-d-to-d(e_x)=0} there is $g\in \I^d(X,R)$ such that 
		\cref{d(e_x)=ad_g(e_x)} holds for all $x\in X$. Then $\Dl-\ad_g\in \wtl\Der(\I^d(X,R))$. Thus, we get \cref{Der(I^d)=IDer(I^d)+wtl-Der(I^d)}. 
	\end{proof}
		
	\begin{prop}\label{inter-IDER-and-wtl-Der}
		We have $\Dl\in\IDer(\I^d(X,R))\cap\wtl\Der(\I^d(X,R))$ if and only if there is $(r_x)_{x\in X}\in\prod_{x\in X} R$ such that for all $f\in \I^d(X,R)$ and $\x\in X_\le^d$ we have
		\begin{align}\label{d(f)(x_y_z)=(r_x-r_z)f(x_y_z)}
			\Dl(f)(\x)=(r_{x_1}-r_{x_d})f(\x).
		\end{align}
	\end{prop}
	\begin{proof}
		By \cref{dl_xf=fdl_x<=>f-diagonal} we have $\ad_g\in \wtl\Der(\I^d(X,R))\iff g\in \D^d(X,R)$, in which case by \cref{gf-and-fd-for-d-in-D^d}
		\begin{align*}
			\ad_g(f)(\x)=g(x_1,\dots,x_1)f(\x)-f(\x)g(x_d,\dots,x_d)=(r_{x_1}-r_{x_d})f(\x) 
		\end{align*}
		with $r_x=g(x,\dots,x)$. Conversely, if $\Dl\in\Der(\I^d(X,R))$ satisfies \cref{d(f)(x_y_z)=(r_x-r_z)f(x_y_z)}, then $\Dl=\ad_g$, where $g=\sum_{x\in X}r_x e_x$. Clearly, $\Dl(e_x)=0$ by \cref{d(f)(x_y_z)=(r_x-r_z)f(x_y_z)}, so $\Dl\in\wtl\Der(\I^d(X,R))$.
	\end{proof}
	
	In the remainder of this section we will study the submodule $\wtl\Der(\I^3(X,R))$.
	
	\subsection{The description of $\wtl\Der(\I^3(X,R))$}\label{sec-wtl-Der(I^3)}
	For $d=3$ the product \cref{(fg)(x)-sum-1,(fg)(x)-sum-2} is the bilinear extension of
	\begin{align}\label{eq:table}
		e_{xyz}e_{uvw}=\delta_{zu}\left(e_{xyw}+e_{xvw}-e_{xzw}\right).
	\end{align}
	In particular, for all $x<z$, $x\le y\le z$ and for every maximal chain $x=x_1\ld x_2\ld\dots\ld x_k=y\ld\dots\ld x_n=z$ in $[x,z]$ we have
	\begin{align*}
		e_{xyz}=e_{xyy}e_{yyz}=\left(e_{x_1x_2x_2}\dots e_{x_{k-1}x_kx_k}\right)\left(e_{x_kx_kx_{k+1}}\dots e_{x_{n-1}x_{n-1}x_n}\right),
	\end{align*}
	where for $k=1$ (resp. $k=n$) the first (resp. second) product on the right-hand side is absent.
	\begin{defn}
		Given $x\le y$ in $X$, define the \textit{$(x,y)$-block} of $\I^3(X,R)$ to be $\B_{xy}=\Span_R\{e_{xzy}\mid x\le z\le y\}$.  
	\end{defn}
	
	Obviously, as an $R$-module, $\I^3(X,R)=\prod_{x\le y}\B_{xy}$. 
	
	\begin{lem}\label{properties-of-B_xy}
		We have 
		\begin{enumerate}
			\item\label{B_xy=e_xIe_y} $\B_{xy}=e_x\I^3(X,R)e_y$;
			\item\label{B_xyB_uv=zero} $\B_{xy}\B_{uv}=\{0\}$, if $y\ne u$;
			\item\label{B_xyB_yz-sst-B_xz} $\B_{xy}\B_{yz}\sst \B_{xz}$.
		\end{enumerate}
	\end{lem}
	\begin{proof}
		Item \cref{B_xy=e_xIe_y} is a consequence of \cref{dl_x.f-and-f.dl_x}. Items \cref{B_xyB_uv=zero,B_xyB_yz-sst-B_xz} follow from \cref{B_xy=e_xIe_y}.
	\end{proof}
	
	\begin{defn}
		Let $f\in \B_{xy}$. The \textit{weight} of $f$ is $\om_{xy}(f):=\sum_{x\le z\le y}f(x,z,y)\in R$. 
	\end{defn}
	
	Obviously, for any fixed $x\le y$ the map $\om_{xy}:\B_{xy}\to R$ is $R$-linear. Its kernel will be denoted by $\K_{xy}$.
	\begin{lem}\label{K_xx-and-K_xy}
		We have
		\begin{enumerate}
			\item\label{K_xx=zero} $\K_{xx}=\{0\}$;
			\item\label{K_xy=span(e_xzy-e_xxy)} $\K_{xy}=\Span_R\{e_{xzy}-e_{xxy}\mid x<z\le y\}$. 
		\end{enumerate}
	\end{lem}
	\begin{proof}
		Item \cref{K_xx=zero} is trivial. For \cref{K_xy=span(e_xzy-e_xxy)} let $f\in\K_{xy}$. Then $f(x,x,y)=-\sum_{x<z\le y}f(x,z,y)$, so that
		\begin{align*}
			f=\sum_{x\le z\le y}f(x,z,y)e_{xzy}=\sum_{x<z\le y}f(x,z,y)(e_{xzy}-e_{xxy})\in \Span_R\{e_{xzy}-e_{xxy}\},
		\end{align*}
		proving $\K_{xy}\sst \Span_R\{e_{xzy}-e_{xxy}\mid x<z\le y\}$. The converse inclusion is clear.
	\end{proof}
	
	\begin{defn}
		Let $x\le y\le z$. Define $\Rr_z:\B_{xy}\to \B_{xz}$ and $\Ll_x:\B_{yz}\to \B_{xz}$  as follows: 
		\begin{align}
			\Rr_z(f)&=\sum_{x\le u\le y}f(x,u,y)e_{xuz},\hspace{-2cm}& f\in \B_{xy},\label{R_z(f)-defn}\\
			\Ll_x(g)&=\sum_{y\le v\le z}g(y,v,z)e_{xvz},\hspace{-2cm}& g\in \B_{yz}.\label{L_x(f)-defn}
		\end{align}
	\end{defn}
	
	The following relations between the $\Rr$-maps and the $\Ll$-maps are straightforward.
	\begin{lem}\label{L-and-R-relations}
		Let $x\le y\le z\le w$. Then 
		\begin{enumerate}
			\item $\Rr_w\Rr_z=\Rr_w$ on $\B_{xy}$;
			\item $\Ll_x\Ll_y=\Ll_x$ on $\B_{zw}$;
			\item $\Ll_x\Rr_w=\Rr_w\Ll_x$ on $\B_{yz}$.
		\end{enumerate}
	\end{lem}
	
	\begin{lem}\label{lem:blocks}
		Given $f\in \B_{xy}$ and $g\in \B_{yz}$, we have
		\begin{align}\label{fg=w(f)L_x(g)+w(g)R_z(f)-w(f)w(g)e_xyz}
			fg=\om_{yz}(g)\Rr_z(f)+\om_{xy}(f)\Ll_x(g)-\om_{xy}(f)\om_{yz}(g)e_{xyz}.
		\end{align}
		Consequently:
		\begin{enumerate}
			\item\label{w_xz(fg)=w_xy(f)w_yz(g)} $\om_{xz}(fg)=\om_{xy}(f)\om_{yz}(g)$;
			\item\label{K_xyK_yz=0} $\K_{xy}\K_{yz}=\{0\}$;
			\item\label{f.e_yyz=R_z(f)-and-e_xyy.g=L_x(g)} $fe_{yyz}=\Rr_z(f)$ and $e_{xyy}g=\Ll_x(g)$;
			\item\label{e_xuy.g=L_x(g)-and-fe_yvz=R_z(f)} if $\om_{yz}(g)=0$ then $e_{xuy}g=\Ll_x(g)$ for every $x\le u\le y$; if $\om_{xy}(f)=0$ then $fe_{yvz}=\Rr_z(f)$ for every $y\le v\le z$.
		\end{enumerate}
	\end{lem}
	\begin{proof}
		By~\eqref{eq:table} we have
		\begin{align*}
			fg&=\sum_{x\le u\le y\le v\le z}f(x,u,y)g(y,v,z)(e_{xuz}+e_{xvz}-e_{xyz})\\
			&=\left(\sum_{y\le v\le z}g(y,v,z)\right)\left(\sum_{x\le u\le y}f(x,u,y)e_{xuz}\right)\\
			&\quad+\left(\sum_{x\le u\le y}f(x,u,y)\right)\left(\sum_{y\le v\le z}g(y,v,z)e_{xvz}\right)\\
			&\quad-\left(\sum_{x\le u\le y}f(x,u,y)\right)\left(\sum_{y\le v\le z}g(y,v,z)\right)e_{xyz}\\
			&=\om_{yz}(g)\Rr_z(f)+\om_{xy}(f)\Ll_x(g)-\om_{xy}(f)\om_{yz}(g)e_{xyz},
		\end{align*}
		which is \cref{fg=w(f)L_x(g)+w(g)R_z(f)-w(f)w(g)e_xyz}. 
		
		To prove \cref{w_xz(fg)=w_xy(f)w_yz(g)}, apply $\om_{xz}$ to both sides of \cref{fg=w(f)L_x(g)+w(g)R_z(f)-w(f)w(g)e_xyz}. By \cref{R_z(f)-defn,L_x(f)-defn} we have $\om_{xz}(\Rr_z(f))=\om_{xy}(f)$ and $\om_{xz}(\Ll_x(g))=\om_{yz}(g)$. Hence, \cref{w_xz(fg)=w_xy(f)w_yz(g)} follows by the linearity of $\om_{xz}$.
		
		Item \cref{K_xyK_yz=0} is an immediate consequence of \cref{w_xz(fg)=w_xy(f)w_yz(g)}.
		
		For \cref{f.e_yyz=R_z(f)-and-e_xyy.g=L_x(g)} apply \cref{fg=w(f)L_x(g)+w(g)R_z(f)-w(f)w(g)e_xyz} with $g=e_{yyz}$:
		\begin{align*}
			fe_{yyz}&=\om_{yz}(e_{yyz})\Rr_z(f)+\om_{xy}(f)\Ll_x(e_{yyz})-\om_{xy}(f)\om_{yz}(e_{yyz})e_{xyz}\\
			&=\Rr_z(f)+\om_{xy}(f)e_{xyz}-\om_{xy}(f)e_{xyz}=\Rr_z(f).
		\end{align*}
		Similarly, $e_{xyy}g=\Ll_x(g)$ follows from \cref{fg=w(f)L_x(g)+w(g)R_z(f)-w(f)w(g)e_xyz} with $f=e_{xyy}$.
		
		If $\om_{yz}(g)=0$, then $fg=\om_{xy}(f)\Ll_x(g)$ by \cref{fg=w(f)L_x(g)+w(g)R_z(f)-w(f)w(g)e_xyz}. In particular, for $f=e_{xuy}$ we get $fg=\Ll_x(g)$, because $\om_{xy}(f)=1$. Similarly, $fe_{yvz}=\Rr_z(f)$, whenever $\om_{xy}(f)=0$. This proves \cref{e_xuy.g=L_x(g)-and-fe_yvz=R_z(f)}.
	\end{proof}
	
	\begin{defn}
		A cover $x\ld y$ is \textit{isolated}, if $x\in\Min(X)$ and $y\in\Max(X)$ (i.e. $\{x,y\}$ is a maximal chain). A pair $(x,y)\in X^2_\le$ is \textit{ordinary}, if $x<y$ and $(x,y)$ is not an isolated cover. A triple $(x,y,z)\in X^3_\le$ is \textit{ordinary}, if $(x,z)$ is an ordinary pair.
		
		Denote by $X^2_o$, $X^3_o$ and $X^2_i$ the sets of ordinary pairs, ordinary triples and isolated covers, respectively. %We have $X^2_<=X^2_o\sqcup X^2_i$.
	\end{defn}
	
	\begin{lem}\label{thm:der}
		Assume that $X$ is finite. Let $\Dl\colon\I^3(X,R)\to\I^3(X,R)$ be an $R$-linear map with $\Dl(e_x)=0$ for all $x$. Then $\Dl\in\wtl\Der(\I^3(X,R))$ if and only if
		\begin{enumerate}[label=(D\arabic*)]
			\item\label{Dl(B_xy)-sst-B_xy} $\Dl(\B_{xy})\sst \B_{xy}$ for all $x\le y$;
			\item\label{Dl(K_xy)-sst-K_xy} $\Dl(\K_{xy})\sst \K_{xy}$ for all $(x,y)\in X^2_o$;
			\item\label{Dl(e_xuz)=Dl(e_xuy)e_yyz+e_xuyDl(e_yyz)} $\Dl(e_{xuz})=\Dl(e_{xuy})e_{yyz}+e_{xuy}\Dl(e_{yyz})$ for all $x<y<z$ and $x\le u\le y$;
			\item\label{Dl(e_xvz)=Dl(e_xyy)e_yvz+e_xyyDl(e_yvz)} $\Dl(e_{xvz})=\Dl(e_{xyy})e_{yvz}+e_{xyy}\Dl(e_{yvz})$ for all $x<y<z$ and $y\le v\le z$.
		\end{enumerate}
	\end{lem}
	\begin{proof}
		The \textit{``only if''} part. Let $\Dl\in\wtl\Der(\I^3(X,R))$. By \cref{properties-of-B_xy}\cref{B_xy=e_xIe_y} for any $f\in \B_{xy}$ we have $f=e_xfe_y$, so by \cref{wtl-Der(I^d)-defn} and the Leibniz rule $\Dl(f)=e_x\Dl(f)e_y\in \B_{xy}$, proving \cref{Dl(B_xy)-sst-B_xy}. 
		
		To prove \cref{Dl(K_xy)-sst-K_xy}, take $(x,y)\in X^2_o$ and $f\in\K_{xy}$. There are $3$ cases.
		
		\textit{Case 1:} $y\not\in\Max(X)$. Then there exists $z>y$. Take $g=e_{yzz}-e_{yyz}\in\K_{yz}$. Since $fg=0$ by \cref{lem:blocks}\cref{K_xyK_yz=0}, then using \cref{fg=w(f)L_x(g)+w(g)R_z(f)-w(f)w(g)e_xyz} together with $\om_{xy}(f)=\om_{yz}(g)=0$ we have
		\begin{align*}
			0&=\Dl(fg)=\Dl(f)g+f\Dl(g)\\
			&=\om_{yz}(g)\Rr_z(\Dl(f))+\om_{xy}(\Dl(f))\Ll_x(g)-\om_{xy}(\Dl(f))\om_{yz}(g)e_{xyz}\\
			&\quad+\om_{yz}(\Dl(g))\Rr_z(f)+\om_{xy}(f)\Ll_x(\Dl(g))-\om_{xy}(f)\om_{yz}(\Dl(g))e_{xyz}\\
			&=\om_{xy}(\Dl(f))\Ll_x(g)+\om_{yz}(\Dl(g))\Rr_z(f)\\
			&=\om_{xy}(\Dl(f))(e_{xzz}-e_{xyz})+\om_{yz}(\Dl(g))\Rr_z(f).
		\end{align*}
		Since $\Rr_z(f)\in\Span_R\{e_{xuz}\mid x\le u\le y\}$ and $y<z$, the value at $(x,z,z)$ gives $\om_{xy}(\Dl(f))=0$.
		
		\textit{Case 2:} $x\not\in\Min(X)$. This case is symmetric to Case 1. Taking $u<x$, $g=e_{uxx}-e_{uux}\in \K_{ux}$, the value of $\Dl(gf)$ at $(u,u,y)$ gives $\om_{xy}(\Dl(f))=0$.
		
		\textit{Case 3:} $x\in\Min(X)$ and $y\in\Max(X)$. Then $(x,y)$ is not a cover, so there is $x<z<y$. For any such $z$ we have $e_{xzy}-e_{xxy}=(e_{xzz}-e_{xxz})e_{zzy}$, so $\Dl(e_{xzy}-e_{xxy})=\Dl(e_{xzz}-e_{xxz})e_{zzy}+(e_{xzz}-e_{xxz})\Dl(e_{zzy})$. Applying $\om_{xy}$ and using \cref{lem:blocks}\cref{w_xz(fg)=w_xy(f)w_yz(g)} we have
		\begin{align}\label{om_xy(Dl(e_xzy-e_xxy))=0}
			\om_{xy}(\Dl(e_{xzy}-e_{xxy}))=\om_{xz}(\Dl(e_{xzz}-e_{xxz}))=0,
		\end{align}
		where the last equality is by Case 1. Similarly, $e_{xyy}-e_{xzy}=e_{xzz}(e_{zyy}-e_{zzy})$ and Case 2 give
		\begin{align}\label{om_xy(Dl(e_xyy-e_xzy))=0}
			\om_{xy}(\Dl(e_{xyy}-e_{xzy}))=\om_{zy}(\Dl(e_{zyy}-e_{zzy}))=0.
		\end{align}
		It follows from \cref{om_xy(Dl(e_xzy-e_xxy))=0,om_xy(Dl(e_xyy-e_xzy))=0} that $\om_{xy}(\Dl(e_{xyy}-e_{xxy}))=0$, so that \cref{om_xy(Dl(e_xzy-e_xxy))=0} holds for $z=y$ as well. Since $f\in \Span_R\{e_{xzy}-e_{xxy}\mid x<z\le y\}$ by \cref{K_xx-and-K_xy}\cref{K_xy=span(e_xzy-e_xxy)}, we conclude that $\om_{xy}(\Dl(f))=0$.
		
		Items \cref{Dl(e_xuz)=Dl(e_xuy)e_yyz+e_xuyDl(e_yyz),Dl(e_xvz)=Dl(e_xyy)e_yvz+e_xyyDl(e_yvz)} are just the Leibniz rule applied to $e_{xuz}=e_{xuy}e_{yyz}$ and $e_{xvz}=e_{xyy}e_{yvz}$, respectively.
		
		The \textit{``if''} part. Assume \cref{Dl(B_xy)-sst-B_xy,Dl(K_xy)-sst-K_xy,Dl(e_xuz)=Dl(e_xuy)e_yyz+e_xuyDl(e_yyz),Dl(e_xvz)=Dl(e_xyy)e_yvz+e_xyyDl(e_yvz)}. By bilinearity it suffices to check 
		\begin{align}\label{Dl(e_xyz.e_uvw)=Dl(e_xyz).e_uvw+e_xyz.Dl(e_uvw)}
			\Dl(e_{xyz}e_{uvw})=\Dl(e_{xyz})e_{uvw}+e_{xyz}\Dl(e_{uvw}).
		\end{align}
		If $z\ne u$, both sides of \cref{Dl(e_xyz.e_uvw)=Dl(e_xyz).e_uvw+e_xyz.Dl(e_uvw)}
		are zero by \cref{Dl(B_xy)-sst-B_xy} and \cref{properties-of-B_xy}\cref{B_xyB_uv=zero}. Let $z=u$. If $x=z$ or $u=w$, then \cref{Dl(e_xyz.e_uvw)=Dl(e_xyz).e_uvw+e_xyz.Dl(e_uvw)} is trivial by \cref{Dl(B_xy)-sst-B_xy} and the fact that $\Dl(e_a)=0$ for all $a\in X$. So let $x<z=u<w$. By \cref{eq:table}, since $e_{xyw}=e_{xyz}e_{zzw}$, $e_{xvw}=e_{xzz}e_{zvw}$ and $e_{xzw}=e_{xzz}e_{zzw}$, we have
		\begin{align}\label{e_xyz.e_zvw=e_xyz.e_zzw+e_xzz.e_zvw-e_xzz.e_zzw}
			e_{xyz}e_{zvw}=e_{xyz}e_{zzw}+e_{xzz}e_{zvw}-e_{xzz}e_{zzw}.
		\end{align}
		Then applying $\Dl$ to both sides of \cref{e_xyz.e_zvw=e_xyz.e_zzw+e_xzz.e_zvw-e_xzz.e_zzw}, by \cref{Dl(e_xuz)=Dl(e_xuy)e_yyz+e_xuyDl(e_yyz),Dl(e_xvz)=Dl(e_xyy)e_yvz+e_xyyDl(e_yvz)} we get
		\begin{align*}
			\Dl(e_{xyz}e_{zvw})&=\Dl(e_{xyz})e_{zzw}+e_{xyz}\Dl(e_{zzw})+\Dl(e_{xzz})e_{zvw}+e_{xzz}\Dl(e_{zvw})\\
			&\quad-\Dl(e_{xzz})e_{zzw}-e_{xzz}\Dl(e_{zzw})\\
			&=\Dl(e_{xyz})e_{zzw}+e_{xzz}\Dl(e_{zvw})\\
			&\quad+(e_{xyz}-e_{xzz})\Dl(e_{zzw})+\Dl(e_{xzz})(e_{zvw}-e_{zzw}).
		\end{align*}
		Hence, \cref{Dl(e_xyz.e_uvw)=Dl(e_xyz).e_uvw+e_xyz.Dl(e_uvw)} is equivalent to
		\begin{align}\label{Dl(e_xyz-e_xzz)(e_zvw-e_zzw)
				+(e_xyz-e_xzz)Dl(e_zvw-e_zzw)=0}
			\Dl(e_{xyz}-e_{xzz})(e_{zvw}-e_{zzw})
			+(e_{xyz}-e_{xzz})\Dl(e_{zvw}-e_{zzw})=0. 
		\end{align}
		Note that $(x,z)$ is ordinary, because $z\not\in\Max(X)$. Then $\Dl(e_{xyz}-e_{xzz})\in \K_{xz}$ by \cref{Dl(K_xy)-sst-K_xy}, whence 
		\begin{align*}
			\Dl(e_{xyz}-e_{xzz})(e_{zvw}-e_{zzw})\in \K_{xz}\K_{zw}=\{0\},
		\end{align*}
		where the last equality is by \cref{lem:blocks}\cref{K_xyK_yz=0}. Similarly, $(e_{xyz}-e_{xzz})\Dl(e_{zvw}-e_{zzw})=0$, because $(z,w)$ is also ordinary.
	\end{proof}
	
	Let $B_2(R)$ be the submodule of $M_2(R)$ consisting of matrices $[a_{ij}]_{i,j=1}^2\in M_2(R)$ with $a_{11}+a_{21}=a_{12}+a_{22}$. 
	
	\begin{cor}\label{A_xy-in-B_2(R)}
		Let $\Dl\in\wtl\Der(\I^3(X,R))$. Given an ordinary cover $x\ld y$, denote by $A_{xy}$ the matrix of $\Dl|_{\B_{xy}}$ with respect to the ordered basis $\{e_{xxy},e_{xyy}\}$. Then $A_{xy}\in B_2(R)$.
	\end{cor}
	\begin{proof}
		Let $A_{xy}=\sm{a}{b}{c}{d}$. We have $\Dl(e_{xxy})=ae_{xxy}+ce_{xyy}$ and $\Dl(e_{xyy})=be_{xxy}+de_{xyy}$, so that $\Dl(e_{xxy}-e_{xyy})=(a-b)e_{xxy}+(c-d)e_{xyy}$. However, $e_{xxy}-e_{xyy}\in\K_{xy}$, so by \cref{Dl(K_xy)-sst-K_xy} we have $a-b+c-d=0$, i.e. $A_{xy}\in B_2(R)$.
	\end{proof}
	
	\begin{thrm}\label{cor:der-param}
		Let $X$ be a finite poset and $R$ a commutative ring. There is a one-to-one correspondence between $\Dl\in\wtl\Der(\I^3(X,R))$ and triples $(\sg,\kp,\tau)$, where
		\begin{enumerate}
			\item\label{sg-props} $\sg\colon X^2_o\to R$, such that $\sg(x,z)=\sg(x,y)+\sg(y,z)$ for all $(x,z)\in X^2_o$ and $x<y<z$;
			\item\label{kp-props} $\kp\colon X^3_o\to\I^3(X,R)$, such that $\kp(x,y,z)\in \K_{xz}$ for all $(x,y,z)\in X^3_o$ and
			\begin{align}
				\kp(x,u,z)&=\Rr_z(\kp(x,u,y))+\Ll_x(\kp(y,y,z)),\quad\forall x\le u\le y,\label{kp-K1}\\
				\kp(x,v,z)&=\Rr_z(\kp(x,y,y))+\Ll_x(\kp(y,v,z)),\quad\forall y\le v\le z,\label{kp-K2}
			\end{align}
			whenever $x<y<z$;
			\item\label{T:X^2-to-M_2(R)} $\tau\colon X^2_i\to M_2(R)$, $\tau(x,y)=\sm{a_{xy}}{b_{xy}}{c_{xy}}{d_{xy}}$, for all $(x,y)\in X^2_i$.
		\end{enumerate}
		The correspondence is
		\begin{align}
			\Dl(e_x)&=0,\label{Dl(e_x)=zero}\\
			\Dl(e_{xyz})&=\sg(x,z)e_{xyz}+\kp(x,y,z), &\text{if }(x,z)\in X^2_o,\label{Dl(e_xyz)=sg(x_z)e_xyz+kp(x_y_z)}\\
			\Dl(e_{xxy})&=a_{xy}e_{xxy}+c_{xy}e_{xyy}, &\label{Dl(e_xxy)=a_xye_xxy+c_xye_xyy}\\
			\Dl(e_{xyy})&=b_{xy}e_{xxy}+d_{xy}e_{xyy}, &\text{if }(x,y)\in X^2_i.\label{Dl(e_xyy)=b_xye_xxy+d_xye_xyy}
		\end{align}
	\end{thrm}
	\begin{proof}
		Given $\Dl\in\wtl\Der(\I^3(X,R))$, put 
		\begin{align}
			\sg(x,y)&:=\om_{xy}(\Dl(e_{xxy})), &(x,y)\in X^2_o,\label{sg-defn}\\
			\kp(x,y,z)&:=\Dl(e_{xyz})-\sg(x,z)e_{xyz}, &(x,y,z)\in X^3_o,\label{kp-defn}
		\end{align}
		so that \cref{Dl(e_xyz)=sg(x_z)e_xyz+kp(x_y_z)} holds.
		Then $\sg(x,y)$ is well-defined by \cref{Dl(B_xy)-sst-B_xy}, and $\kp(x,y,z)\in\K_{xz}$ by \cref{Dl(B_xy)-sst-B_xy,Dl(K_xy)-sst-K_xy}, because 
		\begin{align}\label{om_xz(kp(x_y_z))=om_xz(Dl(e_xyz-e_xxz))}
			\om_{xz}(\kp(x,y,z))=\om_{xz}(\Dl(e_{xyz}))-\om_{xz}(\Dl(e_{xxz}))\om_{xz}(e_{xyz})=\om_{xz}(\Dl(e_{xyz}-e_{xxz})).
		\end{align}
		Using successively \cref{Dl(e_xuz)=Dl(e_xuy)e_yyz+e_xuyDl(e_yyz)}, \cref{Dl(e_xyz)=sg(x_z)e_xyz+kp(x_y_z)} and \cref{f.e_yyz=R_z(f)-and-e_xyy.g=L_x(g),e_xuy.g=L_x(g)-and-fe_yvz=R_z(f)} of \cref{lem:blocks} we have
		\begin{align}
			\Dl(e_{xuz})&=\Dl(e_{xuy})e_{yyz}+e_{xuy}\Dl(e_{yyz})\notag\\
			&=(\sg(x,y)e_{xuy}+\kp(x,u,y))e_{yyz}+e_{xuy}(\sg(y,z)e_{yyz}+\kp(y,y,z))\notag\\
			&=(\sg(x,y)+\sg(y,z))e_{xuz}+\Rr_z(\kp(x,u,y))+\Ll_x(\kp(y,y,z)).\label{Dl(e_xuz)=(sg(x_y)+sg(y_z))e_xuz+...}
		\end{align}
		On the other hand, by \cref{Dl(e_xyz)=sg(x_z)e_xyz+kp(x_y_z)}
		\begin{align}\label{Dl(e_xuz)=sg(x_z)e_xuz+...}
			\Dl(e_{xuz})=\sg(x,z)e_{xuz}+\kp(x,u,z).
		\end{align}
		Then
		\begin{align*}
			\sg(x,z)&=\om_{xz}(\Dl(e_{xuz}))=\sg(x,y)+\sg(y,z),\\
			\kp(x,u,z)&=\Dl(e_{xuz})-\sg(x,z)e_{xuz}=\Rr_z(\kp(x,u,y))+\Ll_x(\kp(y,y,z)),
		\end{align*}
		proving \cref{sg-props} and \cref{kp-K1}. Similarly, \cref{Dl(e_xvz)=Dl(e_xyy)e_yvz+e_xyyDl(e_yvz)} gives \cref{kp-K2}, so \cref{kp-props} is also completely proved. If $(x,y)\in X^2_i$, then $\B_{xy}$ is a free $R$-module with (an ordered) basis $\{e_{xxy},e_{xyy}\}$. In view of \cref{Dl(B_xy)-sst-B_xy} we can define $\tau(x,y)$ to be the matrix of $\Dl|_{\B_{xy}}$ with respect to this basis. Thus, we get \cref{T:X^2-to-M_2(R)}, and \cref{Dl(e_xxy)=a_xye_xxy+c_xye_xyy,Dl(e_xyy)=b_xye_xxy+d_xye_xyy} hold by the definition of $\tau(x,y)$.
		
		Conversely, given a triple $(\sg,\kp,\tau)$ satisfying \cref{sg-props,kp-props,T:X^2-to-M_2(R)}, define a linear map $\Dl:\I^3(X,R)\to\I^3(X,R)$ by \cref{Dl(e_x)=zero,Dl(e_xyz)=sg(x_z)e_xyz+kp(x_y_z),Dl(e_xxy)=a_xye_xxy+c_xye_xyy,Dl(e_xyy)=b_xye_xxy+d_xye_xyy}. Then $\Dl(e_x)=0$ and \cref{Dl(B_xy)-sst-B_xy} are immediate by definition. Recall from \cref{K_xx-and-K_xy}\cref{K_xy=span(e_xzy-e_xxy)} that $e_{xzy}-e_{xxy}$ with $x<z\le y$ generate $\K_{xy}$ as an $R$-module. Then by \cref{Dl(e_xyz)=sg(x_z)e_xyz+kp(x_y_z),kp-props} we have
		\begin{align*}
			\Dl(e_{xzy}-e_{xxy})=\sg(x,y)(e_{xzy}-e_{xxy})+\kp(x,z,y)-\kp(x,x,y)\in\K_{xy},
		\end{align*}
		which gives \cref{Dl(K_xy)-sst-K_xy}. Comparing \cref{Dl(e_xuz)=(sg(x_y)+sg(y_z))e_xuz+...,Dl(e_xuz)=sg(x_z)e_xuz+...} above, we see that \cref{sg-props,kp-K1} imply \cref{Dl(e_xuz)=Dl(e_xuy)e_yyz+e_xuyDl(e_yyz)}. Similarly, \cref{Dl(e_xvz)=Dl(e_xyy)e_yvz+e_xyyDl(e_yvz)} is explained by \cref{sg-props,kp-K2}. By \cref{thm:der} we conclude that $\Dl\in\wtl\Der(\I^3(X,R))$.
		
		Let us show that the correspondence between $\Dl$ and $(\sg,\kp,\tau)$ is one-to-one. For short, denote $(\sg,\kp,\tau)$ by $T$ and let $\Dl_T$ be the derivation associated to $T$. Similarly, let $T_\Dl=(\sg_\Dl,\kp_\Dl,\tau_\Dl)$ be the triple associated to $\Dl\in\wtl\Der(\I^3(X,R))$. Given $(x,y)\in X^2_o$, by \cref{Dl(e_xyz)=sg(x_z)e_xyz+kp(x_y_z),sg-defn} we have 
		\begin{align}\label{sg_Dl_T=sg}
			\sg_{\Dl_T}(x,y)=\om_{xy}(\Dl_T(e_{xxy}))=\om_{xy}(\sg(x,y)e_{xxy}+\kp(x,x,y))=\sg(x,y).
		\end{align}
		Furthermore, for all $(x,y,z)\in X^3_o$ by \cref{kp-defn,Dl(e_xyz)=sg(x_z)e_xyz+kp(x_y_z),sg_Dl_T=sg}
		\begin{align*}
			\kp_{\Dl_T}(x,y,z)&=\Dl_T(e_{xyz})-\sg_{\Dl_T}(x,z)e_{xyz}\\
			&=\sg(x,z)e_{xyz}+\kp(x,y,z)-\sg(x,z)e_{xyz}=\kp(x,y,z).
		\end{align*}
		Obviously, $\tau_{\Dl_T}(x,y)=\tau(x,y)$ for all $(x,y)\in X^2_i$ by \cref{Dl(e_xxy)=a_xye_xxy+c_xye_xyy,Dl(e_xyy)=b_xye_xxy+d_xye_xyy}, as $\tau_{\Dl_T}(x,y)$ is the matrix of $\Dl_T|_{\B_{xy}}$ with respect to the basis $\{e_{xxy},e_{xyy}\}$. Now, given $(x,y,z)\in X^3_o$, by \cref{kp-defn,sg-defn,Dl(e_xyz)=sg(x_z)e_xyz+kp(x_y_z)}
		\begin{align*}
			\Dl_{T_\Dl}(e_{xyz})&=\sg_\Dl(x,z)e_{xyz}+\kp_\Dl(x,y,z)\\
			&=\sg_\Dl(x,z)e_{xyz}+\Dl(e_{xyz})-\sg_\Dl(x,z)e_{xyz}=\Dl(e_{xyz}).
		\end{align*}
		Finally, $\Dl_{T_\Dl}|_{\B_{xy}}=\Dl|_{\B_{xy}}$ for all $(x,y)\in X^2_i$, as both $R$-module endomorphisms have the same matrix $\tau(x,y)$ with respect to $\{e_{xxy},e_{xyy}\}$.
	\end{proof}
	
	\begin{exm}\label{prop:universal}
		For every finite poset $X$, the following linear maps belong to $\wtl\Der(\I^3(X,R))$:
		\begin{enumerate}
			\item $\Dl_\sg(e_x)=0$, $\Dl_\sg(e_{xyz})=\sg(x,z)e_{xyz}$, if $(x,z)\in X^2_o$, and $\Dl_\sg(e_{xyz})=0$, if $(x,z)\in X^2_i$, for any $\sg\colon X^2_o\to R$ such that $\sg(x,z)=\sg(x,y)+\sg(y,z)$ for all $(x,z)\in X^2_o$ and $x<y<z$;
			\item\label{from-A-in-M_2(R)-to-wtl-Der} $\Dl_{xy}^A$, for any $A\in M_2(R)$ and $(x,y)\in X^2_i$, where $\Dl_{xy}^A(\B_{xy})\sst\B_{xy}$, the matrix of $\Dl_{xy}^A|_{\B_{xy}}$ with respect to $\{e_{xxy},e_{xyy}\}$ is $A$ and $\Dl_{xy}^A(\B_{uv})=\{0\}$ for all $(u,v)\ne (x,y)$;
			\item $\Dl_1(e_{xyz})=e_{xzz}-e_{xyz}$ for all $x\le y\le z$;
			\item $\Dl_2(e_{xyz})=e_{xyz}-e_{xxz}$ for all $x\le y\le z$.
		\end{enumerate}
	\end{exm}
	\begin{proof}
		It is obvious that $\Dl_\sg\in\wtl\Der(\I^3(X,R))$ is the derivation associated to the triple $(\sg,0,0)$. It is also clear that $\Dl_{xy}^A$ comes from the triple $(0,0,\tau)$ with $\tau(x,y)=A$ and $\tau(u,v)=0$ for any $(u,v)\in X^2_i$ distinct from $(x,y)$. As to $\Dl_1$, the corresponding triple is $(0,\kp,\tau)$, where $\kp(x,y,z)=e_{xzz}-e_{xyz}\in\K_{xz}$ for all $(x,y,z)\in X^3_o$ and $\tau(x,y)=\sm{-1}010$ for all $(x,y)\in X^2_i$. Indeed, let us check \cref{kp-K1,kp-K2} for this $\kp$. Let $(x,y,z)\in X^3_o$, $x\le u\le y$ and $y\le v\le z$. Then
		\begin{align*}
			\kp(x,u,z)&=e_{xzz}-e_{xuz}=(e_{xyz}-e_{xuz})+(e_{xzz}-e_{xyz})\\
			&=\Rr_z(e_{xyy}-e_{xuy})+\Ll_x(e_{yzz}-e_{yyz})=\Rr_z(\kp(x,u,y))+\Ll_x(\kp(y,y,z)),\\
			\kp(x,v,z)&=e_{xzz}-e_{xvz}=0+\Ll_x(e_{yzz}-e_{yvz})=\Rr_z(\kp(x,y,y))+\Ll_x(\kp(y,v,z)).
		\end{align*}
		Similarly, $\Dl_2$ corresponds to the triple $(0,\kp,\tau)$, where $\kp(x,y,z)=e_{xyz}-e_{xxz}\in\K_{xz}$ for all $(x,y,z)\in X^3_o$ and $\tau(x,y)=\sm 0{-1}01$ for all $(x,y)\in X^2_i$.
	\end{proof}
	
	\subsection{The case where the intervals of $X$ are chains}\label{sec-Der-chains}
	
	In this subsection we assume that $X$ is finite and for all $x\le y$ in $X$ the interval $[x,y]$ is a chain.
	
	\begin{lem}\label{from-A-in-B_2(R)-to-wtl-Der}
		Let $A\in B_2(R)$ and $x\ld y$ be an ordinary cover in $X$. Then there exists $\Dl\in\wtl\Der(\I^3(X,R))$ such that the matrix of $\Dl|_{\B_{xy}}$ with respect to $\{e_{xxy},e_{xyy}\}$ is $A$ and $\Dl(\B_{uv})=\{0\}$ for all covers $(u,v)\ne (x,y)$.
	\end{lem}
	\begin{proof}
		Let $A=\sm abcd$. Let us first construct $\sg:X^2_o\to R$ satisfying \cref{cor:der-param}\cref{sg-props}. Define $\sg(x,y)=a+c$ and $\sg(x',y')=0$ for any ordinary cover $x'\ld y'$ distinct from $(x,y)$. Now, given an arbitrary $(u,w)\in X^2_o$ there are unique $u=x_1\ld x_2\ld\dots\ld x_k=w$. Then set 
		\begin{align*}
			\sg(u,w):=\sum_{i=1}^{k-1}\sg(x_i,x_{i+1}),
		\end{align*}
		which is well-defined because $x_i\ld x_{i+1}$ is an ordinary cover for all $1\le i\le k-1$. Let us prove that $\sg(u,w)=\sg(u,v)+\sg(v,w)$ for any $u<v<w$. There is a unique $1<l<k$ such that $v=x_l$. Hence, 
		\begin{align*}
			\sg(u,w)=\sum_{i=1}^{k-1}\sg(x_i,x_{i+1})=\sum_{i=1}^{l-1}\sg(x_i,x_{i+1})+\sum_{i=l}^{k-1}\sg(x_i,x_{i+1})=\sg(u,v)+\sg(v,w).
		\end{align*}
		
		Now we construct $\kp:X^3_o\to\I^3(X,R)$ satisfying \cref{cor:der-param}\cref{kp-props}. Define $\kp(x,x,y)=c(e_{xyy}-e_{xxy})$, $\kp(x,y,y)=b(e_{xxy}-e_{xyy})$ and $\kp(u,u,v)=\kp(u,v,v)=0$ for any ordinary cover $u\ld v$ distinct from $(x,y)$. Given an arbitrary $(u,v,w)\in X^3_o$, there are unique $u=x_1\ld x_2\ld\dots\ld x_l=v\ld\dots\ld x_k=w$. Then set 
		\begin{align*}
			\kp(u,v,w):=\Ll_u\Rr_w\left(\sum_{i=1}^{l-1}\kp(x_i,x_{i+1},x_{i+1})+\sum_{i=l}^{k-1}\kp(x_i,x_i,x_{i+1})\right),
		\end{align*}
		which is well-defined because $x_i\ld x_{i+1}$ is an ordinary cover for all $1\le i\le k-1$. For $u\ld w$ this gives the values above, and $\kp(u,v,w)\in\K_{uw}$, because $\Ll_u\Rr_w$ preserves the weight. Let us prove 
		\begin{align*}
			\kp(u,p,w)=\Rr_w(\kp(u,p,v))+\Ll_u(\kp(v,v,w))
		\end{align*}
		for all $u<v<w$ and $u\le p\le v$. Let $1\le m\le l$ such that $p=x_m$. Then using \cref{L-and-R-relations} we have
		\begin{align*}
			\Rr_w(\kp(u,p,v))&=\Rr_w\Ll_u\Rr_v\left(\sum_{i=1}^{m-1}\kp(x_i,x_{i+1},x_{i+1})+\sum_{i=m}^{l-1}\kp(x_i,x_i,x_{i+1})\right)\\
			&=\Ll_u\Rr_w\left(\sum_{i=1}^{m-1}\kp(x_i,x_{i+1},x_{i+1})+\sum_{i=m}^{l-1}\kp(x_i,x_i,x_{i+1})\right)
		\end{align*}
		and
		\begin{align*}
			\Ll_u(\kp(v,v,w))&=\Ll_u\Ll_v\Rr_w\left(\sum_{i=l}^{k-1}\kp(x_i,x_i,x_{i+1})\right)=\Ll_u\Rr_w\left(\sum_{i=l}^{k-1}\kp(x_i,x_i,x_{i+1})\right),
		\end{align*}
		whence
		\begin{align*}
			\Rr_w(\kp(u,p,v))+\Ll_u(\kp(v,v,w))&=\Ll_u\Rr_w\left(\sum_{i=1}^{m-1}\kp(x_i,x_{i+1},x_{i+1})+\sum_{i=m}^{k-1}\kp(x_i,x_i,x_{i+1})\right)\\
			&=\kp(u,p,w).
		\end{align*}
		Similarly
		\begin{align*}
			\kp(u,q,w)=\Rr_w(\kp(u,v,v))+\Ll_u(\kp(v,q,w))
		\end{align*}
		for all $u<v<w$ and $v\le q\le w$. Hence, $\kp$ satisfies \cref{cor:der-param}\cref{kp-props}. Let $\Dl\in\wtl\Der(\I^3(X,R))$ be the derivation corresponding to the triple $(\sg,\kp,0)$ as in \cref{cor:der-param}. By \cref{Dl(e_xyz)=sg(x_z)e_xyz+kp(x_y_z)} we have
		\begin{align*}
			\Dl(e_{xxy})&=\sg(x,y)e_{xxy}+\kp(x,x,y)=(a+c)e_{xxy}+c(e_{xyy}-e_{xxy})=ae_{xxy}+ce_{xyy},\\
			\Dl(e_{xyy})&=\sg(x,y)e_{xyy}+\kp(x,y,y)=(a+c)e_{xyy}+b(e_{xxy}-e_{xyy})\\
			&=be_{xxy}+(a+c-b)e_{xyy}=be_{xxy}+de_{xyy},
		\end{align*}
		where the last equality is due to $A\in B_2(R)$. This shows that the matrix of $\Dl|_{\B_{xy}}$ with respect to $\{e_{xxy},e_{xyy}\}$ is $A$. Furthermore, by the construction $\Dl(e_{uuv})=\Dl(e_{uvv})=0$, i.e. $\Dl(\B_{uv})=\{0\}$, for any cover $(u,v)\ne (x,y)$.
	\end{proof}

	\begin{thrm}\label{wtl-Der(Inc^3)-decomp}
		Let $R$ be a commutative ring and $X$ a finite poset such that any interval $[x,y]\sst X$ is a chain. Then there is an isomorphism of $R$-modules:
		\begin{align}\label{wtl-Der(Inc^3)-cong-oplus}
			\wtl\Der(\I^3(X,R))\cong\left(\bigoplus_{x\ld y\text{ in }X^2_o}B_2(R)\right)\oplus\left(\bigoplus_{x\ld y\text{ in }X^2_i}M_2(R)\right).
		\end{align}
		In particular, $\wtl\Der(\I^3(X,R))$ is a free $R$-module of rank $3|X^2_\ld\cap X^2_o|+4|X^2_i|$.
	\end{thrm}
	\begin{proof}
		Let $\Dl\in \wtl\Der(\I^3(X,R))$. For each $x\ld y$, let $A_{xy}\in M_2(R)$ be the matrix of $\Dl|_{\B_{xy}}$ with respect to $\{e_{xxy},e_{xyy}\}$. If $(x,y)\in X^2_o$, then $A_{xy}\in B_2(R)$ by \cref{A_xy-in-B_2(R)}. Fixing an ordering on $X^2_\ld$ in a suitable way, we may define a map
		\begin{align*}
			\mathcal{F}:\wtl\Der(\I^3(X,R))\to\left(\bigoplus_{x\ld y\text{ in }X^2_o}B_2(R)\right)\oplus\left(\bigoplus_{x\ld y\text{ in }X^2_i}M_2(R)\right)
		\end{align*} 
		sending $\Dl$ to $(A_{xy})_{x\ld y}$. It is clear that $\mathcal{F}$ is $R$-linear. It is injective, because, by the Leibniz rule, each $\Dl\in \Der(\I^3(X,R))$ is uniquely determined by its values on the generators $\{e_x\mid x\in X\}\cup \left(\bigcup_{x\ld y}\{e_{xxy},e_{xyy}\}\right)$ of $\I^3(X,R)$. Given $(A_{xy})_{x\ld y}$, let $\Dl_{xy}\in  \wtl\Der(\I^3(X,R))$ be given by \cref{from-A-in-B_2(R)-to-wtl-Der}, whenever $(x,y)\in X^2_o$, or by \cref{prop:universal}\cref{from-A-in-M_2(R)-to-wtl-Der}, whenever $(x,y)\in X^2_i$. Then $\mathcal{F}\left(\sum_{x\ld y}\Dl_{xy}\right)=(A_{xy})_{x\ld y}$, showing that $\mathcal{F}$ is also surjective.
	\end{proof}
	
	%%%%%%%%%%%%%%%%%%%%%%%%%%%%%%%%%%%%%%%%%%%
	\section{The automorphisms of $\I^d(X,R)$}\label{sec-automorphisms}
	%%%%%%%%%%%%%%%%%%%%%%%%%%%%%%%%%%%%%%%%%%%
	
	Within this section $R$ will be a commutative ring. Denote by $\Aut(\I^d(X,R))$ the group of $R$-algebra automorphisms of $\I^d(X,R)$ and by $\Aut(X)$ the group of order automorphisms of $X$. Given an invertible $g\in \I^d(X,R)$, let $\xi_g$ be the corresponding \textit{inner} automorphism of $\I^d(X,R)$ given by $\xi_g(f)=gfg\m$ for all $f\in \I^d(X,R)$. Inner automorphisms form a normal subgroup of $\Aut(\I^d(X,R))$ which will be denoted by $\Inn(\I^d(X,R))$.
	
	\subsection{The decomposition of the group $\Aut(\I^d(X,R))$}\label{sec-Aut(I^d)}
	
	In this subsection we additionally assume that $R$ is indecomposable.
	\begin{lem}\label{reduce-Phi-to-Phi(dl_x)=dl_vf(x)}
		Let $\Phi\in\Aut(\I^d(X,R))$. Then there are $\vf\in\Aut(X)$ and an invertible $g\in \I^d(X,R)$ such that 
		\begin{align}\label{(xi_g-circ-Phi)(dl_x)=dl_vf(x)}
			(\xi_g\circ\Phi)(e_x)=e_{\vf(x)}
		\end{align}
		for all $x\in X$.
	\end{lem}
	\begin{proof}
		We know from the proof of \cref{I^3(X_R)-cong-I^3(Y_S)=>X-cong-Y} that there is $\vf\in\Aut(X)$ such that $\Phi(e_x)$ is conjugate to $e_{\vf(x)}$ for all $x\in X$. We are left to show that the corresponding inner automorphism can be chosen uniformly for all $x\in X$. 
		
		Similarly to \cite[Lemma 3]{Kh-aut}, define
		\begin{align}\label{g=sum-Phi(dl_vf-inv(x))(x_y_z)e_xyz}
			g=\sum_{\x\in X_\le^d}\Phi(e_{\vf\m(x_1)})(\x)e_{\x}.
		\end{align}
		Since $\Phi(e_{\vf\m(x)})$ is conjugate to $e_x$, by \cref{f-idemp<=>f-conj-to-diag-idemp,diag-idemp-uniqueness} we have $\Phi(e_{\vf\m(x)})_\D=e_x$. Then 
		\begin{align*}
			g(x,\dots,x)=\Phi(e_{\vf\m(x)})(x,\dots,x)=\Phi(e_{\vf\m(x)})_\D(x,\dots,x)=e_x(x,\dots,x)=1
		\end{align*}
		for all $x\in X$. Therefore, $g$ is invertible by \cref{inv-elem-of-I^n}.
		
		Let us now prove \cref{(xi_g-circ-Phi)(dl_x)=dl_vf(x)}. For each fixed $x\in X$ by \cref{dl_x.f-and-f.dl_x,g=sum-Phi(dl_vf-inv(x))(x_y_z)e_xyz} we have
		\begin{align}\label{dl_vf(x)g=sum}
			e_{\vf(x)}g=\sum_{x_1=\vf(x)}\Phi(e_x)(\x)e_{\x}.
		\end{align}
		Now, for all $\x\in X_\le^d$ using \cref{(fg)(x)-sum-1,(fg)(x)-sum-2,g=sum-Phi(dl_vf-inv(x))(x_y_z)e_xyz} we have
		\begin{align*}
			(g\Phi(e_x))(\x)&=\sum_{1\le s<d}\Phi(e_{\vf\m(x_1)})(\x_1^s,\y_{s+1}^d)\Phi(e_x)(\z_1^s,\x_{s+1}^d)\\
			&\quad-\sum_{1\le s<d-1}\Phi(e_{\vf\m(x_1)})(\x_1^s,\y_{s+1}^{d-1},x_{s+1})\Phi(e_x)(x_{s+1},\z_2^{s+1},\x_{s+2}^d)\\
			&=(\Phi(e_{\vf\m(x_1)})\Phi(e_x))(\x).
		\end{align*}
		If $x_1\ne \vf(x)$, then $\Phi(e_{\vf\m(x_1)})\Phi(e_x)=0$, because $e_{\vf\m(x_1)}e_x=0$. Otherwise, clearly, $\Phi(e_{\vf\m(x_1)})\Phi(e_x)=\Phi(e_x)$, because $e_x^2=e_x$. Comparing this with \cref{dl_vf(x)g=sum}, we conclude that $e_{\vf(x)}g=g\Phi(e_x)$ for all $x\in X$, proving \cref{(xi_g-circ-Phi)(dl_x)=dl_vf(x)}.
	\end{proof}
	
	Let $\vf\in\Aut(X)$. Given $\x=(x_1,\dots,x_d)\in X_\le^d$, let us introduce the following notation: $\vf(\x):=(\vf(x_1),\dots,\vf(x_d))\in X_\le^d$. It is easy to see that $\vf$ induces $\wht\vf\in\Aut(\I^d(X,R))$ given by
	\begin{align*}
		\wht\vf(f)=\sum f(\vf\m(\x))e_{\x}.
	\end{align*}
	Observe that $\wht\vf(e_{\x})=e_{\vf(\x)}$ for all $\x\in X_\le^d$. In particular,
	\begin{align}\label{wht-vf(dl_x)=dl_vf(x)}
		\wht\vf(e_x)=e_{\vf(x)}
	\end{align}
	for all $x\in X$. Let
	\begin{align*}
		\wht{\Aut(X)}=\{\wht\vf\mid \vf\in\Aut(X)\}\sst\Aut(\I^d(X,R)).
	\end{align*}
	Clearly, $\wht{\vf\circ\psi}=\wht\vf\circ\wht\psi$ for all $\vf,\psi\in\Aut(X)$ and
	\begin{align}\label{wht-id=id}
		\wht{\id_X}=\id_{\I^d(X,R)},
	\end{align}
	so $\wht{\Aut(X)}$ is a subgroup of $\Aut(\I^d(X,R))$. Denote also
	\begin{align}\label{wtl-Aut(I^d)-defn}
		\wtl\Aut(\I^d(X,R))=\{\Phi\in\Aut(\I^d(X,R))\mid \Phi(e_x)=e_x\text{ for all }x\in X\}.
	\end{align}
	It is obvious that $\wtl\Aut(\I^d(X,R))$ is a subgroup of $\Aut(\I^d(X,R))$. The automorphisms from $\wtl\Aut(\I^d(X,R))$ will be called \textit{multiplicative}. As an immediate consequence of \cref{reduce-Phi-to-Phi(dl_x)=dl_vf(x)}, we get the following.

	\begin{thrm}\label{Aut=Inn.Aut(X).wtl-Aut}
		Let $X$ be a locally finite poset and $R$ an indecomposable commutative ring. Then
		\begin{align}
			\Aut(\I^d(X,R))&=\Inn(\I^d(X,R))\circ\wht{\Aut(X)}\circ\wtl\Aut(\I^d(X,R))\label{Aut=Inn-circ-Aut(X)-circ-wtl-Aut}\\
			&=\Inn(\I^d(X,R))\circ\wtl\Aut(\I^d(X,R))\circ\wht{\Aut(X)}\label{Aut=Inn-circ-wtl-Aut-circ-Aut(X)}\\
			&=\wht{\Aut(X)}\circ\wtl\Aut(\I^d(X,R))\circ\Inn(\I^d(X,R))\label{Aut=Aut(X)-circ-wtl-Aut-circ-Inn}\\
			&=\wtl\Aut(\I^d(X,R))\circ\wht{\Aut(X)}\circ\Inn(\I^d(X,R)).\label{Aut=wtl-Aut-circ-Aut(X)-Inn}
		\end{align}
	\end{thrm}
	\begin{proof}
		Let $\Phi\in\Aut(\I^d(X,R))$. By \cref{reduce-Phi-to-Phi(dl_x)=dl_vf(x)} there exist $\vf\in\Aut(X)$ and an invertible $g\in \I^d(X,R)$ such that 
		\cref{(xi_g-circ-Phi)(dl_x)=dl_vf(x)} holds for all $x\in X$. Then $(\wht{\vf\m}\circ\xi_g\circ\Phi)(e_x)=\wht{\vf\m}(e_{\vf(x)})=e_x$ for all $x\in X$ by \cref{wht-vf(dl_x)=dl_vf(x)}, i.e. $\wht{\vf\m}\circ\xi_g\circ\Phi\in \wtl\Aut(\I^d(X,R))$. Hence, we get \cref{Aut=Inn-circ-Aut(X)-circ-wtl-Aut}. On the other hand, $(\xi_g\circ\Phi\circ\wht{\vf\m})(e_x)=(\xi_g\circ\Phi)(e_{\vf\m(x)})=e_x$ for all $x\in X$ by \cref{(xi_g-circ-Phi)(dl_x)=dl_vf(x),wht-vf(dl_x)=dl_vf(x)}, so that $\xi_g\circ\Phi\circ\wht{\vf\m}\in \wtl\Aut(\I^d(X,R))$. This proves \cref{Aut=Inn-circ-wtl-Aut-circ-Aut(X)}.
		
		Observe that $\xi_g\circ\Phi=\Phi\circ\xi_{\Phi\m(g)}$ for any unit $g\in \I^d(X,R)$ and an arbitrary $\Phi\in\Aut(\I^d(X,R))$. This explains \cref{Aut=Aut(X)-circ-wtl-Aut-circ-Inn,Aut=wtl-Aut-circ-Aut(X)-Inn}.
	\end{proof}

	\begin{prop}
		We have 
		\begin{align}\label{wht-Aut(X)-cap-(Inn-circ-wtl-Aut(Inc^3))}
			\wht{\Aut(X)}\cap(\wtl\Aut(\I^d(X,R))\circ\Inn(\I^d(X,R)))=\{\id\}.
		\end{align}
		Furthermore, $\Phi\in\wtl\Aut(\I^d(X,R))\cap\Inn(\I^d(X,R))$ if and only if there is $(r_x)_{x\in X}\in\prod_{x\in X} R^*$ such that for all $f\in \I^d(X,R)$ and $\x\in X_\le^d$ we have
		\begin{align}\label{Phi(f)(x_y_z)=r_xf(x_y_z)r_z-inv}
			\Phi(f)(\x)=r_{x_1}f(\x)r\m_{x_d}.
		\end{align}
	\end{prop}
	\begin{proof}
		Since $(\xi_g(e_x))_\D=e_x$ by \cref{f-mapsto-f(x_..._x)-homo}, we have $\xi_g(e_x)=e_x+h$, where $h\in J(\I^d(X,R))$. Applying $\Phi\in \wtl\Aut(\I^d(X,R))$, we get $\Phi(\xi_g(e_x))=e_x+\Phi(h)$, where $\Phi(h)\in J(\I^d(X,R))$. On the other hand, for any $\Psi\in \wht{\Aut(X)}$ we have $\Psi(e_x)=e_{\vf(x)}$ for some $\vf\in\Aut(X)$ by \cref{wht-vf(dl_x)=dl_vf(x)}. Equality $e_{\vf(x)}=e_x+\Phi(h)$ implies $\vf(x)=x$, since otherwise, using \cref{J(I^d(X_R))-descr}, we would have 
		\begin{align*}
			1&=e_{\vf(x)}(\vf(x),\dots,\vf(x))=(e_x+\Phi(h))(\vf(x),\dots,\vf(x))\\
			&=\Phi(h)(\vf(x),\dots,\vf(x))\in J(R), 
		\end{align*}
		a contradiction. Thus, $\vf=\id_X$, whence $\Psi=\id_{\I^d(X,R)}$ by \cref{wht-id=id}. This proves \cref{wht-Aut(X)-cap-(Inn-circ-wtl-Aut(Inc^3))}.
		
		For \cref{Phi(f)(x_y_z)=r_xf(x_y_z)r_z-inv}, observe by \cref{dl_xf=fdl_x<=>f-diagonal} that $\xi_g\in \wtl\Aut(\I^d(X,R))\iff g\in \D^d(X,R)$. In this case, by \cref{gf-and-fd-for-d-in-D^d} we have
		\begin{align*}
			\xi_g(f)(\x)=g(x_1,\dots,x_1)f(\x)g(x_d,\dots,x_d)\m. 
		\end{align*}
		Thus, \cref{Phi(f)(x_y_z)=r_xf(x_y_z)r_z-inv} holds with $r_x=g(x,\dots,x)$. Conversely, if $\Phi\in\Aut(\I^d(X,R))$ satisfies \cref{Phi(f)(x_y_z)=r_xf(x_y_z)r_z-inv}, then $\Phi=\xi_g$, where $g=\sum_{x\in X}r_x e_x$. It is also obvious by \cref{Phi(f)(x_y_z)=r_xf(x_y_z)r_z-inv} that $\Phi(e_x)=e_x$, so $\Phi\in\wtl\Aut(\I^d(X,R))$.
	\end{proof}

	In view of \cref{Aut=Inn.Aut(X).wtl-Aut} it remains to study the subgroup $\wtl\Aut(\I^3(X,R))$.
	
	\subsection{The description of $\wtl\Aut(\I^3(X,R))$}\label{sec-wtl-Aut(I^3)}
	The results of this subsection hold over an arbitrary commutative ring.
	
	\begin{lem}\label{thm:endo}
		Assume that $X$ is finite. Let $\Phi\colon\I^3(X,R)\to\I^3(X,R)$ be an $R$-linear map with $\Phi(e_x)=e_x$ for all $x$. Suppose that $\Phi$ satisfies the following conditions:
		\begin{enumerate}[label=(H\arabic*)]
			\item\label{Phi(B_xy)-sst-B_xy} $\Phi(\B_{xy})\sst \B_{xy}$ for all $x\le y$;
			\item\label{Phi(K_xy)-sst-K_xy} $\Phi(\K_{xy})\sst \K_{xy}$ for all $(x,y)\in X^2_o$;
			\item\label{Phi(e_xuz)=Phi(e_xuy)Phi(e_yyz)} $\Phi(e_{xuz})=\Phi(e_{xuy})\Phi(e_{yyz})$ for all $x<y<z$ and $x\le u\le y$;
			\item\label{Phi(e_xvz)=Phi(e_xyy)Phi(e_yvz)} $\Phi(e_{xvz})=\Phi(e_{xyy})\Phi(e_{yvz})$ for all $x<y<z$ and $y\le v\le z$.
		\end{enumerate}
		Then $\Phi$ is an endomorphism of $\I^3(X,R)$. Conversely, if $\Phi$ is a surjective endomorphism of $\I^3(X,R)$, then $\Phi$ satisfies \cref{Phi(B_xy)-sst-B_xy,Phi(K_xy)-sst-K_xy,Phi(e_xuz)=Phi(e_xuy)Phi(e_yyz),Phi(e_xvz)=Phi(e_xyy)Phi(e_yvz)}.
	\end{lem}
	\begin{proof}
		The \textit{``if''} part. Assume \cref{Phi(B_xy)-sst-B_xy,Phi(K_xy)-sst-K_xy,Phi(e_xuz)=Phi(e_xuy)Phi(e_yyz),Phi(e_xvz)=Phi(e_xyy)Phi(e_yvz)}. By bilinearity it suffices to check 
		\begin{align}\label{Phi(e_xyz.e_uvw)=Phi(e_xyz)Phi(e_uvw)}
			\Phi(e_{xyz}e_{uvw})=\Phi(e_{xyz})\Phi(e_{uvw}).
		\end{align}
		If $z\ne u$, both sides of \cref{Phi(e_xyz.e_uvw)=Phi(e_xyz)Phi(e_uvw)}
		are zero by \cref{Phi(B_xy)-sst-B_xy} and \cref{properties-of-B_xy}\cref{B_xyB_uv=zero}. Let $z=u$. If $x=z$ or $u=w$, then \cref{Phi(e_xyz.e_uvw)=Phi(e_xyz)Phi(e_uvw)} is trivial by \cref{Phi(B_xy)-sst-B_xy} and the fact that $\Phi(e_a)=e_a$ for all $a\in X$. So let $x<z=u<w$. 
		As in the proof of \cref{thm:der}, we are going to use \cref{e_xyz.e_zvw=e_xyz.e_zzw+e_xzz.e_zvw-e_xzz.e_zzw}. Applying $\Phi$ to both sides of \cref{e_xyz.e_zvw=e_xyz.e_zzw+e_xzz.e_zvw-e_xzz.e_zzw}, by \cref{Phi(e_xuz)=Phi(e_xuy)Phi(e_yyz),Phi(e_xvz)=Phi(e_xyy)Phi(e_yvz)} we get
		\begin{align*}
			\Phi(e_{xyz}e_{zvw})&=\Phi(e_{xyz})\Phi(e_{zzw})+\Phi(e_{xzz})\Phi(e_{zvw})-\Phi(e_{xzz})\Phi(e_{zzw}).
		\end{align*}
		Hence, \cref{Phi(e_xyz.e_uvw)=Phi(e_xyz)Phi(e_uvw)} is equivalent to
		\begin{align}\label{Phi(e_xyz-e_xzz)Phi(e_zvw-e_zzw)=0}
			\Phi(e_{xyz}-e_{xzz})\Phi(e_{zvw}-e_{zzw})=0. 
		\end{align}
		Note that $(x,z)$ and $(z,w)$ are ordinary, because $z\not\in\Min(X)\cup\Max(X)$. Hence, $\Phi(e_{xyz}-e_{xzz})\in \K_{xz}$ and $\Phi(e_{zvw}-e_{zzw})\in\K_{zw}$ by \cref{Phi(K_xy)-sst-K_xy}. Then 
		\begin{align*}
			\Phi(e_{xyz}-e_{xzz})\Phi(e_{zvw}-e_{zzw})\in \K_{xz}\K_{zw}=\{0\},
		\end{align*}
		where the last equality is by \cref{lem:blocks}\cref{K_xyK_yz=0}.

		The \textit{``only if''} part. Let $\Phi$ be a surjective endomorphism of $\I^3(X,R)$. By \cref{properties-of-B_xy}\cref{B_xy=e_xIe_y} for any $f\in \B_{xy}$ we have $f=e_xfe_y$, so $\Phi(f)=e_x\Phi(f)e_y\in \B_{xy}$, proving \cref{Phi(B_xy)-sst-B_xy}. Moreover, $f=\Phi(h)$ for some $h\in\I^3(X,R)$, whence $f=e_x\Phi(h)e_y=\Phi(e_xhe_y)$. Thus,
		\begin{align}\label{Phi(B_xy)=B_xy}
			\Phi(\B_{xy})=\B_{xy}\text{ for all }x\le y.
		\end{align}
		
		To prove \cref{Phi(K_xy)-sst-K_xy}, take $(x,y)\in X^2_o$ and $f\in\K_{xy}$, and set $\gm:=\om_{xy}(\Phi(f))$. We need to show that $\gm=0$. There are $3$ cases.
		
		\textit{Case 1:} $y\not\in\Max(X)$. Then there exists $z>y$. Take an arbitrary $g\in\K_{yz}$. Since $fg=0$ by \cref{lem:blocks}\cref{K_xyK_yz=0}, then using \cref{Phi(B_xy)-sst-B_xy} and \cref{fg=w(f)L_x(g)+w(g)R_z(f)-w(f)w(g)e_xyz} we have
		\begin{align}\label{0=Phi(f)Phi(g)}
			0&=\Phi(fg)=\Phi(f)\Phi(g)\notag\\
			&=\om_{yz}(\Phi(g))\Rr_z(\Phi(f))+\gm\Ll_x(\Phi(g))-\gm\om_{yz}(\Phi(g))e_{xyz}.
		\end{align}
		Applying $\om_{xz}$ to $\Phi(f)\Phi(g)=0$, by \cref{lem:blocks}\cref{w_xz(fg)=w_xy(f)w_yz(g)} we get $\gm\om_{yz}(\Phi(g))=0$. Since $\Rr_z(\Phi(f))\in\Span_R\{e_{xuz}\mid x\le u\le y\}$ and $y<z$, the value of \cref{0=Phi(f)Phi(g)} at $(x,z,z)$ then gives $\gm\Phi(g)(y,z,z)=0$. Thus,
		\begin{align}\label{gm.om_yz(Phi(g))=0=gm.Phi(g)(y_z_z)}
			\gm\om_{yz}(\Phi(g))=0=\gm\Phi(g)(y,z,z)\text{ for all }g\in\K_{yz}.
		\end{align}
		By \cref{Phi(B_xy)=B_xy} there are $g_1,g_2\in\B_{yz}$ such that $\Phi(g_1)=e_{yyz}$ and $\Phi(g_2)=e_{yzz}-e_{yyz}$. Write $g_i=r_ie_{yyz}+h_i$, where $r_i=\om_{yz}(g_i)$ and $h_i\in\K_{yz}$, $i=1,2$. Then
		\begin{align}
			e_{yyz}&=r_1\Phi(e_{yyz})+\Phi(h_1),\label{e_yyz=r_1Phi(e_yyz)+Phi(h_1)}\\
			e_{yzz}-e_{yyz}&=r_2\Phi(e_{yyz})+\Phi(h_2).\label{e_yzz-e_yyz=r_2Phi(e_yyz)+Phi(h_2)}
		\end{align}
		Denote $\af:=\om_{yz}(\Phi(e_{yyz}))$ and $\bt:=\Phi(e_{yyz})(y,z,z)$. Applying $\om_{yz}$ to \cref{e_yyz=r_1Phi(e_yyz)+Phi(h_1)} and multiplying by $\gm$, we obtain $\gm=\gm r_1\af$ in view of \cref{gm.om_yz(Phi(g))=0=gm.Phi(g)(y_z_z)}. Similarly, taking the values of \cref{e_yyz=r_1Phi(e_yyz)+Phi(h_1),e_yzz-e_yyz=r_2Phi(e_yyz)+Phi(h_2)} at $(y,z,z)$ and multiplying them by $\gm$, we obtain $0=\gm r_1\bt$ and $\gm=\gm r_2\bt$, respectively. Therefore, since $R$ is commutative, we conclude that
		\begin{align*}
			\gm=\gm r_2\bt=(\gm r_1\af)r_2\bt=(\gm r_1\bt)r_2\af=0.
		\end{align*}
		
		\textit{Case 2:} $x\not\in\Min(X)$. This case is symmetric to Case 1. Taking $u<x$ and $g\in\K_{ux}$, we have $0=\Phi(gf)=\Phi(g)\Phi(f)$. Applying $\om_{uy}$ and then taking the value at $(u,u,y)$, we get
		\begin{align*}
			\gm\om_{ux}(\Phi(g))=0=\gm\Phi(g)(u,u,x)\text{ for all }g\in\K_{ux}.
		\end{align*}
		It remains to repeat the remaining part of Case 1 with $\B_{ux}$ in place of $\B_{yz}$, the elements $e_{uxx}$ and $e_{uux}-e_{uxx}$ in place of $e_{yyz}$ and $e_{yzz}-e_{yyz}$, respectively, and the values at $(u,u,x)$ in place of the values at $(y,z,z)$.
		
		\textit{Case 3:} $x\in\Min(X)$ and $y\in\Max(X)$. Then $(x,y)$ is not a cover, so there is $x<z<y$. For any such $z$ we have $e_{xzy}-e_{xxy}=(e_{xzz}-e_{xxz})e_{zzy}$, so $\Phi(e_{xzy}-e_{xxy})=\Phi(e_{xzz}-e_{xxz})\Phi(e_{zzy})$. Applying $\om_{xy}$ and using \cref{Phi(B_xy)-sst-B_xy} and \cref{lem:blocks}\cref{w_xz(fg)=w_xy(f)w_yz(g)} we have
		\begin{align}\label{om_xy(Phi(e_xzy-e_xxy))=0}
			\om_{xy}(\Phi(e_{xzy}-e_{xxy}))=\om_{xz}(\Phi(e_{xzz}-e_{xxz}))\om_{zy}(\Phi(e_{zzy}))=0,
		\end{align}
		where the last equality is by Case 1 (note that $e_{xzz}-e_{xxz}\in\K_{xz}$ and $(x,z)\in X^2_o$). Similarly, $e_{xyy}-e_{xzy}=e_{xzz}(e_{zyy}-e_{zzy})$ and Case 2 give
		\begin{align}\label{om_xy(Phi(e_xyy-e_xzy))=0}
			\om_{xy}(\Phi(e_{xyy}-e_{xzy}))=\om_{xz}(\Phi(e_{xzz}))\om_{zy}(\Phi(e_{zyy}-e_{zzy}))=0.
		\end{align}
		It follows from \cref{om_xy(Phi(e_xzy-e_xxy))=0,om_xy(Phi(e_xyy-e_xzy))=0} that $\om_{xy}(\Phi(e_{xyy}-e_{xxy}))=0$, so that \cref{om_xy(Phi(e_xzy-e_xxy))=0} holds for $z=y$ as well. Since $f\in \Span_R\{e_{xzy}-e_{xxy}\mid x<z\le y\}$ by \cref{K_xx-and-K_xy}\cref{K_xy=span(e_xzy-e_xxy)}, we conclude that $\gm=\om_{xy}(\Phi(f))=0$.
		
		Items \cref{Phi(e_xuz)=Phi(e_xuy)Phi(e_yyz),Phi(e_xvz)=Phi(e_xyy)Phi(e_yvz)} are just the multiplicativity of $\Phi$ applied to $e_{xuz}=e_{xuy}e_{yyz}$ and $e_{xvz}=e_{xyy}e_{yvz}$, respectively.
	\end{proof}
	
	%For $x\le y\le z$ we agree that $\pi(x,x)=1$ and $\kp(x,x,x)=0$ (recall that $\K_{xx}=\{0\}$ by \cref{K_xx-and-K_xy}\cref{K_xx=zero}).
	
	\begin{thrm}\label{cor:aut-param}
		Let $X$ be a finite poset and $R$ a commutative ring. There is a one-to-one correspondence between $\Phi\in\wtl\Aut(\I^3(X,R))$ and triples $(\pi,\kp,\tau)$, where
		\begin{enumerate}
			\item\label{pi-props} $\pi\colon X^2_o\to R^*$, such that $\pi(x,z)=\pi(x,y)\pi(y,z)$ for all $(x,z)\in X^2_o$ and $x<y<z$;
			\item\label{kp-aut-props} $\kp\colon X^3_o\to\I^3(X,R)$, such that $\kp(x,y,z)\in \K_{xz}$ for all $(x,y,z)\in X^3_o$,
			\begin{align}
				\kp(x,u,z)&=\pi(y,z)\Rr_z(\kp(x,u,y))+\pi(x,y)\Ll_x(\kp(y,y,z)),\quad \forall x\le u\le y,\label{kp-K1-aut}\\
				\kp(x,v,z)&=\pi(y,z)\Rr_z(\kp(x,y,y))+\pi(x,y)\Ll_x(\kp(y,v,z)),\quad \forall y\le v\le z,\label{kp-K2-aut}
			\end{align}
			whenever $x<y<z$, and the $R$-linear map $\B_{xz}\to\B_{xz}$ given by 
			\begin{align}\label{e_xyz-mapsto-pi(x_z)e_xyz+kp(x_y_z)}
				e_{xyz}\mapsto\pi(x,z)e_{xyz}+\kp(x,y,z), 
			\end{align}
			$x\le y\le z$, is bijective for all $(x,z)\in X^2_o$;
			\item\label{T:X^2-to-GL_2(R)} $\tau\colon X^2_i\to \mathrm{GL}_2(R)$, $\tau(x,y)=\sm{a_{xy}}{b_{xy}}{c_{xy}}{d_{xy}}$, for all $(x,y)\in X^2_i$.
		\end{enumerate}
		The correspondence is
		\begin{align}
			\Phi(e_x)&=e_x,\label{Phi(e_x)=e_x}\\
			\Phi(e_{xyz})&=\pi(x,z)e_{xyz}+\kp(x,y,z), &\text{if }(x,z)\in X^2_o,\label{Phi(e_xyz)=pi(x_z)e_xyz+kp(x_y_z)}\\
			\Phi(e_{xxy})&=a_{xy}e_{xxy}+c_{xy}e_{xyy}, &\label{Phi(e_xxy)=a_xye_xxy+c_xye_xyy}\\
			\Phi(e_{xyy})&=b_{xy}e_{xxy}+d_{xy}e_{xyy}, &\text{if }(x,y)\in X^2_i.\label{Phi(e_xyy)=b_xye_xxy+d_xye_xyy}
		\end{align}
	\end{thrm}
	\begin{proof}
		Note first that if $(x,z)\in X^2_o$ and $x<y<z$, then the pairs $(x,y)$ and $(y,z)$ are ordinary, because $y\not\in\Max(X)\cup\Min(X)$. Thus, all the terms in \cref{kp-K1-aut,kp-K2-aut} are defined.
		
		Given $\Phi\in\wtl\Aut(\I^3(X,R))$, we have $\Phi\m\in\wtl\Aut(\I^3(X,R))$. By \cref{thm:endo} both $\Phi$ and $\Phi\m$ satisfy \cref{Phi(B_xy)-sst-B_xy,Phi(K_xy)-sst-K_xy,Phi(e_xuz)=Phi(e_xuy)Phi(e_yyz),Phi(e_xvz)=Phi(e_xyy)Phi(e_yvz)}. In particular, $\B_{xy}=\Phi(\Phi\m(\B_{xy}))\sst\Phi(\B_{xy})\sst\B_{xy}$ and, similarly, for $\K_{xy}$ with $(x,y)\in X^2_o$, i.e.
		\begin{align}\label{Phi(B_xy)=B_xy-and-Phi(K_xy)=K_xy}
			\Phi(\B_{xy})=\B_{xy}\text{ for all }x\le y\quad\text{and}\quad \Phi(\K_{xy})=\K_{xy}\text{ for all }(x,y)\in X^2_o.
		\end{align}
		Put
		\begin{align}
			\pi(x,y)&:=\om_{xy}(\Phi(e_{xxy})), &(x,y)\in X^2_o,\label{pi-defn}\\
			\kp(x,y,z)&:=\Phi(e_{xyz})-\pi(x,z)e_{xyz}, &(x,y,z)\in X^3_o,\label{kp-aut-defn}
		\end{align}
		so that \cref{Phi(e_xyz)=pi(x_z)e_xyz+kp(x_y_z)} holds. Then $\pi(x,y)$ is well-defined by \cref{Phi(B_xy)-sst-B_xy}, and $\kp(x,y,z)\in\K_{xz}$ by \cref{Phi(B_xy)-sst-B_xy,Phi(K_xy)-sst-K_xy}, because
		\begin{align}\label{om_xz(kp(x_y_z))=om_xz(Phi(e_xyz-e_xxz))}
			\om_{xz}(\kp(x,y,z))&=\om_{xz}(\Phi(e_{xyz}))-\om_{xz}(\Phi(e_{xxz}))\om_{xz}(e_{xyz})\notag\\
			&=\om_{xz}(\Phi(e_{xyz}-e_{xxz}))=0.
		\end{align}
		Moreover, $\om_{xz}(\Phi(e_{xyz}))=\pi(x,z)$ for all $x\le y\le z$ by \cref{om_xz(kp(x_y_z))=om_xz(Phi(e_xyz-e_xxz))}, whence $\om_{xz}(\Phi(f))=\pi(x,z)\om_{xz}(f)$ for any $f\in\B_{xz}$. Since $\om_{xz}(\B_{xz})=R$ and $\Phi(\B_{xz})=\B_{xz}$ by \cref{Phi(B_xy)=B_xy-and-Phi(K_xy)=K_xy}, we get $R=\om_{xz}(\Phi(\B_{xz}))=\pi(x,z)R$. Thus, $\pi(x,z)\in R^*$, as $R$ is commutative.
		
		Let $x<y<z$ and $x\le u\le y$. Using successively \cref{Phi(e_xuz)=Phi(e_xuy)Phi(e_yyz)}, \cref{Phi(e_xyz)=pi(x_z)e_xyz+kp(x_y_z)} and \cref{K_xyK_yz=0,f.e_yyz=R_z(f)-and-e_xyy.g=L_x(g),e_xuy.g=L_x(g)-and-fe_yvz=R_z(f)} of \cref{lem:blocks} we have
		\begin{align}
			\Phi(e_{xuz})&=\Phi(e_{xuy})\Phi(e_{yyz})\notag\\
			&=(\pi(x,y)e_{xuy}+\kp(x,u,y))(\pi(y,z)e_{yyz}+\kp(y,y,z))\notag\\
			&=\pi(x,y)\pi(y,z)e_{xuz}+\pi(y,z)\Rr_z(\kp(x,u,y))+\pi(x,y)\Ll_x(\kp(y,y,z)).\label{Phi(e_xuz)=pi(x_y)pi(y_z)e_xuz+...}
		\end{align}
		On the other hand, by \cref{Phi(e_xyz)=pi(x_z)e_xyz+kp(x_y_z)}
		\begin{align}\label{Phi(e_xuz)=pi(x_z)e_xuz+...}
			\Phi(e_{xuz})=\pi(x,z)e_{xuz}+\kp(x,u,z).
		\end{align}
		Then, since $\kp(x,u,y),\kp(y,y,z)$ have zero weight and $\Rr_z,\Ll_x$ preserve the weight,
		\begin{align*}
			\pi(x,z)&=\om_{xz}(\Phi(e_{xuz}))=\pi(x,y)\pi(y,z),\\
			\kp(x,u,z)&=\Phi(e_{xuz})-\pi(x,z)e_{xuz}=\pi(y,z)\Rr_z(\kp(x,u,y))+\pi(x,y)\Ll_x(\kp(y,y,z)),
		\end{align*}
		proving \cref{pi-props} and \cref{kp-K1-aut}. Similarly, let $x<y<z$ and $y\le v\le z$. Then \cref{Phi(e_xvz)=Phi(e_xyy)Phi(e_yvz)} and \cref{Phi(e_xyz)=pi(x_z)e_xyz+kp(x_y_z)} together with \cref{K_xyK_yz=0,f.e_yyz=R_z(f)-and-e_xyy.g=L_x(g),e_xuy.g=L_x(g)-and-fe_yvz=R_z(f)} of \cref{lem:blocks} give
		\begin{align*}
			\Phi(e_{xvz})&=\Phi(e_{xyy})\Phi(e_{yvz})=(\pi(x,y)e_{xyy}+\kp(x,y,y))(\pi(y,z)e_{yvz}+\kp(y,v,z))\\
			&=\pi(x,y)\pi(y,z)e_{xvz}+\pi(y,z)\Rr_z(\kp(x,y,y))+\pi(x,y)\Ll_x(\kp(y,v,z)).
		\end{align*}
		Comparing this with $\Phi(e_{xvz})=\pi(x,z)e_{xvz}+\kp(x,v,z)$, we obtain \cref{kp-K2-aut}. Finally, for $(x,z)\in X^2_o$ the map \cref{e_xyz-mapsto-pi(x_z)e_xyz+kp(x_y_z)} is $\Phi|_{\B_{xz}}$ by \cref{Phi(e_xyz)=pi(x_z)e_xyz+kp(x_y_z)}, so it is bijective by \cref{Phi(B_xy)=B_xy-and-Phi(K_xy)=K_xy}. Thus, \cref{kp-aut-props} is also completely proved. If $(x,y)\in X^2_i$, then $\B_{xy}$ is a free $R$-module with (an ordered) basis $\{e_{xxy},e_{xyy}\}$. In view of \cref{Phi(B_xy)-sst-B_xy} we can define $\tau(x,y)$ to be the matrix of $\Phi|_{\B_{xy}}$ with respect to this basis. It is invertible by \cref{Phi(B_xy)=B_xy-and-Phi(K_xy)=K_xy}, because its inverse is the matrix of $\Phi\m|_{\B_{xy}}$. Thus, we get \cref{T:X^2-to-GL_2(R)}, and \cref{Phi(e_xxy)=a_xye_xxy+c_xye_xyy,Phi(e_xyy)=b_xye_xxy+d_xye_xyy} hold by the definition of $\tau(x,y)$.
		
		Conversely, given a triple $(\pi,\kp,\tau)$ satisfying \cref{pi-props,kp-aut-props,T:X^2-to-GL_2(R)}, define a linear map $\Phi:\I^3(X,R)\to\I^3(X,R)$ by \cref{Phi(e_x)=e_x,Phi(e_xyz)=pi(x_z)e_xyz+kp(x_y_z),Phi(e_xxy)=a_xye_xxy+c_xye_xyy,Phi(e_xyy)=b_xye_xxy+d_xye_xyy}. Then $\Phi(e_x)=e_x$ and \cref{Phi(B_xy)-sst-B_xy} are immediate by definition. Recall from \cref{K_xx-and-K_xy}\cref{K_xy=span(e_xzy-e_xxy)} that $e_{xzy}-e_{xxy}$ with $x<z\le y$ generate $\K_{xy}$ as an $R$-module. Then by \cref{Phi(e_xyz)=pi(x_z)e_xyz+kp(x_y_z),kp-aut-props} we have
		\begin{align*}
			\Phi(e_{xzy}-e_{xxy})=\pi(x,y)(e_{xzy}-e_{xxy})+\kp(x,z,y)-\kp(x,x,y)\in\K_{xy},
		\end{align*}
		which gives \cref{Phi(K_xy)-sst-K_xy}. Comparing \cref{Phi(e_xuz)=pi(x_y)pi(y_z)e_xuz+...,Phi(e_xuz)=pi(x_z)e_xuz+...} above (their proof used only \cref{Phi(e_xyz)=pi(x_z)e_xyz+kp(x_y_z)}, $\kp(x,y,z)\in\K_{xz}$ and \cref{lem:blocks}), we see that \cref{pi-props,kp-K1-aut} imply \cref{Phi(e_xuz)=Phi(e_xuy)Phi(e_yyz)}. Similarly, \cref{Phi(e_xvz)=Phi(e_xyy)Phi(e_yvz)} is explained by \cref{pi-props,kp-K2-aut}. By \cref{thm:endo} we conclude that $\Phi$ is an endomorphism of $\I^3(X,R)$, which is $R$-linear by construction. Furthermore, $\Phi(\B_{xz})\sst\B_{xz}$ and $\Phi|_{\B_{xz}}$ is bijective for all $x\le z$. Indeed, this is clear if $x=z$, since $\B_{xx}=Re_x$ and $\Phi(e_x)=e_x$. For $(x,z)\in X^2_o$ this is the bijectivity assumption in \cref{kp-aut-props}; and for $(x,z)\in X^2_i$ the matrix of $\Phi|_{\B_{xz}}$ with respect to the basis $\{e_{xxz},e_{xzz}\}$ is $\tau(x,z)\in \mathrm{GL}_2(R)$. Since $\I^3(X,R)=\prod_{x\le z}\B_{xz}$, the map $\Phi$ is bijective, i.e. $\Phi\in\wtl\Aut(\I^3(X,R))$.
		
		Let us show that the correspondence between $\Phi$ and $(\pi,\kp,\tau)$ is one-to-one. For short, denote $(\pi,\kp,\tau)$ by $T$ and let $\Phi_T$ be the automorphism associated to $T$. Similarly, let $T_\Phi=(\pi_\Phi,\kp_\Phi,\tau_\Phi)$ be the triple associated to $\Phi\in\wtl\Aut(\I^3(X,R))$. Given $(x,y)\in X^2_o$, by \cref{Phi(e_xyz)=pi(x_z)e_xyz+kp(x_y_z),pi-defn} we have
		\begin{align}\label{pi_Phi_T=pi}
			\pi_{\Phi_T}(x,y)=\om_{xy}(\Phi_T(e_{xxy}))=\om_{xy}(\pi(x,y)e_{xxy}+\kp(x,x,y))=\pi(x,y).
		\end{align}
		Furthermore, for all $(x,y,z)\in X^3_o$ by \cref{kp-aut-defn,Phi(e_xyz)=pi(x_z)e_xyz+kp(x_y_z),pi_Phi_T=pi}
		\begin{align*}
			\kp_{\Phi_T}(x,y,z)&=\Phi_T(e_{xyz})-\pi_{\Phi_T}(x,z)e_{xyz}\\
			&=\pi(x,z)e_{xyz}+\kp(x,y,z)-\pi(x,z)e_{xyz}=\kp(x,y,z).
		\end{align*}
		Obviously, $\tau_{\Phi_T}(x,y)=\tau(x,y)$ for all $(x,y)\in X^2_i$ by \cref{Phi(e_xxy)=a_xye_xxy+c_xye_xyy,Phi(e_xyy)=b_xye_xxy+d_xye_xyy}, as $\tau_{\Phi_T}(x,y)$ is the matrix of $\Phi_T|_{\B_{xy}}$ with respect to the basis $\{e_{xxy},e_{xyy}\}$. Now, given $(x,y,z)\in X^3_o$, by \cref{kp-aut-defn,pi-defn,Phi(e_xyz)=pi(x_z)e_xyz+kp(x_y_z)}
		\begin{align*}
			\Phi_{T_\Phi}(e_{xyz})&=\pi_\Phi(x,z)e_{xyz}+\kp_\Phi(x,y,z)\\
			&=\pi_\Phi(x,z)e_{xyz}+\Phi(e_{xyz})-\pi_\Phi(x,z)e_{xyz}=\Phi(e_{xyz}).
		\end{align*}
		Finally, $\Phi_{T_\Phi}|_{\B_{xy}}=\Phi|_{\B_{xy}}$ for all $(x,y)\in X^2_i$, as both $R$-module endomorphisms have the same matrix $\tau_\Phi(x,y)$ with respect to $\{e_{xxy},e_{xyy}\}$. Thus, $\Phi_{T_\Phi},\Phi\in\wtl\Aut(\I^3(X,R))$ coincide on the natural basis of $\I^3(X,R)$, so $\Phi_{T_\Phi}=\Phi$.
	\end{proof}
	
	\begin{exm}\label{prop:universal-aut}
		For every finite poset $X$, the following linear maps belong to $\wtl\Aut(\I^3(X,R))$:
		\begin{enumerate}
			\item $\Phi_\pi(e_x)=e_x$, $\Phi_\pi(e_{xyz})=\pi(x,z)e_{xyz}$, if $(x,z)\in X^2_o$, and $\Phi_\pi(e_{xyz})=e_{xyz}$, if $(x,z)\in X^2_i$, for any $\pi\colon X^2_o\to R^*$ such that $\pi(x,z)=\pi(x,y)\pi(y,z)$ for all $(x,z)\in X^2_o$ and $x<y<z$;
			\item\label{from-A-in-GL_2(R)-to-wtl-Aut} $\Phi_{xy}^A$, for any $A\in\mathrm{GL}_2(R)$ and $(x,y)\in X^2_i$, where $\Phi_{xy}^A(\B_{xy})\sst\B_{xy}$, the matrix of $\Phi_{xy}^A|_{\B_{xy}}$ with respect to $\{e_{xxy},e_{xyy}\}$ is $A$ and $\Phi_{xy}^A|_{\B_{uv}}=\id$ for all $(u,v)\ne (x,y)$;
			\item $\Phi_{s,t}=\id+s\Dl_1+t\Dl_2$, i.e. $\Phi_{s,t}(e_{xyz})=e_{xyz}+s(e_{xzz}-e_{xyz})+t(e_{xyz}-e_{xxz})$ for all $x\le y\le z$, for any $s,t\in R$ such that $1-s+t\in R^*$, where $\Dl_1,\Dl_2$ are the derivations from \cref{prop:universal}.
		\end{enumerate}
	\end{exm}
	\begin{proof}
		It is obvious that $\Phi_\pi\in\wtl\Aut(\I^3(X,R))$ is the automorphism associated to the triple $(\pi,0,\tau)$ with $\tau(x,y)=\sm1001$ for all $(x,y)\in X^2_i$. It is also clear that $\Phi_{xy}^A$ comes from the triple $(\pi,0,\tau)$ with $\pi(u,v)=1$ for all $(u,v)\in X^2_o$, $\tau(x,y)=A$ and $\tau(u,v)=\sm1001$ for any $(u,v)\in X^2_i$ distinct from $(x,y)$. As to $\Phi_{s,t}$, the corresponding triple is $(\pi,\kp,\tau)$, where $\pi(x,z)=1$, $\kp(x,y,z)=s(e_{xzz}-e_{xyz})+t(e_{xyz}-e_{xxz})\in\K_{xz}$ for all $(x,y,z)\in X^3_o$, and $\tau(x,y)=\sm{1-s}{-t}{s}{1+t}$ for all $(x,y)\in X^2_i$. Indeed, since \cref{kp-K1-aut,kp-K2-aut} with $\pi\equiv 1$ are linear in $\kp$, it suffices to check them for $\kp_1(x,y,z)=e_{xzz}-e_{xyz}$ and $\kp_2(x,y,z)=e_{xyz}-e_{xxz}$ (as $\kp=s\kp_1+t\kp_2$). Let $(x,y,z)\in X^3_o$, $x\le u\le y$ and $y\le v\le z$. Then
		\begin{align*}
			\kp_1(x,u,z)&=e_{xzz}-e_{xuz}=(e_{xyz}-e_{xuz})+(e_{xzz}-e_{xyz})\\
			&=\Rr_z(e_{xyy}-e_{xuy})+\Ll_x(e_{yzz}-e_{yyz})=\Rr_z(\kp_1(x,u,y))+\Ll_x(\kp_1(y,y,z)),\\
			\kp_1(x,v,z)&=e_{xzz}-e_{xvz}=0+\Ll_x(e_{yzz}-e_{yvz})=\Rr_z(\kp_1(x,y,y))+\Ll_x(\kp_1(y,v,z)),\\
			\kp_2(x,u,z)&=e_{xuz}-e_{xxz}=\Rr_z(e_{xuy}-e_{xxy})+0=\Rr_z(\kp_2(x,u,y))+\Ll_x(\kp_2(y,y,z)),\\
			\kp_2(x,v,z)&=e_{xvz}-e_{xxz}=(e_{xyz}-e_{xxz})+(e_{xvz}-e_{xyz})\\
			&=\Rr_z(e_{xyy}-e_{xxy})+\Ll_x(e_{yvz}-e_{yyz})=\Rr_z(\kp_2(x,y,y))+\Ll_x(\kp_2(y,v,z)).
		\end{align*}
		Put $p:=1-s+t\in R^*$. Then $\Phi_{s,t}(e_{xxz})=e_{xxz}+s(e_{xzz}-e_{xxz})$, and for any $f=\sum_{x\le y\le z}f(x,y,z)e_{xyz}\in\K_{xz}$ we have
		\begin{align*}
			\Phi_{s,t}(f)=f+s\om_{xz}(f)e_{xzz}-sf+tf-t\om_{xz}(f)e_{xxz}=(1-s+t)f=pf.
		\end{align*}
		Since $\B_{xz}=Re_{xxz}\oplus\K_{xz}$, the map $\Phi_{s,t}|_{\B_{xz}}$ is bijective for all $(x,z)\in X^2_o$ with the inverse $re_{xxz}+g\mapsto re_{xxz}+p\m(g-rs(e_{xzz}-e_{xxz}))$, $r\in R$, $g\in\K_{xz}$. This proves \cref{cor:aut-param}\cref{kp-aut-props}. Furthermore, for all $(x,y)\in X^2_i$ we have $\Phi_{s,t}(e_{xxy})=(1-s)e_{xxy}+se_{xyy}$ and $\Phi_{s,t}(e_{xyy})=-te_{xxy}+(1+t)e_{xyy}$, so that the matrix of $\Phi_{s,t}|_{\B_{xy}}$ with respect to $\{e_{xxy},e_{xyy}\}$ is $\tau(x,y)$ and $\det\tau(x,y)=(1-s)(1+t)+st=p\in R^*$. Thus, $\tau(x,y)\in\mathrm{GL}_2(R)$ for all $(x,y)\in X^2_i$, and $\Phi_{s,t}\in\wtl\Aut(\I^3(X,R))$ by \cref{cor:aut-param}.
		
		Observe that if $X$ is not an antichain, then $1-s+t\in R^*$ is also necessary for $\Phi_{s,t}$ to be an automorphism. Indeed, take $x<z$ in $X$ and $k=e_{xzz}-e_{xxz}\in\K_{xz}$. Since $\Phi_{s,t}(\B_{xz})\sst\B_{xz}$ and $\om_{xz}(\Phi_{s,t}(f))=\om_{xz}(f)$ for any $f\in\B_{xz}$, a bijective $\Phi_{s,t}$ maps $\K_{xz}$ onto itself, so $k=\Phi_{s,t}(k')=pk'$ for some $k'\in\K_{xz}$. Comparing the coefficients at $e_{xzz}$, we see that $p$ has a right inverse in $R$, i.e. $p\in R^*$.
	\end{proof}
	
	It is straightforward to see that $B_2(R)$ is closed under the matrix product and contains the identity matrix, so $B_2(R)$ is a subring of $M_2(R)$. Moreover, if $A\in B_2(R)$ is invertible, then $A\m\in B_2(R)$. Denote by $B_2(R)^*$ the group of units of $B_2(R)$. Hence, $B_2(R)^*$ is a subgroup of $\mathrm{GL}_2(R)$ which coincides with $B_2(R)\cap \mathrm{GL}_2(R)$. If $A=\sm abcd\in B_2(R)$ and $P:=a+c=b+d$, then $\det A=ad-bc=a(P-b)-b(P-a)=P(a-b)$, so $A\in B_2(R)^*$ if and only if $P,a-b\in R^*$. 
	
	\begin{cor}\label{A_xy-in-B_2(R)-aut}
		Let $\Phi\in\wtl\Aut(\I^3(X,R))$. Given an ordinary cover $x\ld y$, denote by $A_{xy}$ the matrix of $\Phi|_{\B_{xy}}$ with respect to the ordered basis $\{e_{xxy},e_{xyy}\}$. Then $A_{xy}\in B_2(R)^*$.
	\end{cor}
	\begin{proof}
		Let $A_{xy}=\sm{a}{b}{c}{d}$. We have $\Phi(e_{xxy})=ae_{xxy}+ce_{xyy}$ and $\Phi(e_{xyy})=be_{xxy}+de_{xyy}$, so that $\Phi(e_{xxy}-e_{xyy})=(a-b)e_{xxy}+(c-d)e_{xyy}$. However, $e_{xxy}-e_{xyy}\in\K_{xy}$, so by \cref{Phi(K_xy)-sst-K_xy} we have $a-b+c-d=0$, i.e. $A_{xy}\in B_2(R)$. Moreover, $A_{xy}$ is invertible by \cref{Phi(B_xy)=B_xy-and-Phi(K_xy)=K_xy}, because its inverse is the matrix of $\Phi\m|_{\B_{xy}}$.
	\end{proof}
	
	\subsection{The case where the intervals of $X$ are chains}\label{sec-Aut-chains}
	
	In this subsection we assume that $X$ is finite and for all $x\le y$ in $X$ the interval $[x,y]$ is a chain. 
	
	\begin{lem}\label{from-A-in-B_2(R)-to-wtl-Aut}
		Let $A\in B_2(R)^*$ and $x\ld y$ be an ordinary cover in $X$. Then there exists $\Phi\in\wtl\Aut(\I^3(X,R))$ such that the matrix of $\Phi|_{\B_{xy}}$ with respect to $\{e_{xxy},e_{xyy}\}$ is $A$ and $\Phi|_{\B_{uv}}=\id$ for all covers $(u,v)\ne (x,y)$.
	\end{lem}
	\begin{proof}
		Let $A=\sm abcd$, so that $a+c=b+d\in R^*$ and $a-b\in R^*$. Let us first construct $\pi:X^2_o\to R^*$ satisfying \cref{cor:aut-param}\cref{pi-props}. Define $\pi(x,y)=a+c$ and $\pi(x',y')=1$ for any ordinary cover $x'\ld y'$ distinct from $(x,y)$. Now, given an arbitrary $(u,w)\in X^2_o$ there are unique $u=x_1\ld x_2\ld\dots\ld x_k=w$. Then set
		\begin{align*}
			\pi(u,w):=\prod_{i=1}^{k-1}\pi(x_i,x_{i+1}),
		\end{align*}
		which is well-defined because $x_i\ld x_{i+1}$ is an ordinary cover for all $1\le i\le k-1$. Let us prove that $\pi(u,w)=\pi(u,v)\pi(v,w)$ for any $u<v<w$. There is a unique $1<l<k$ such that $v=x_l$. Hence,
		\begin{align*}
			\pi(u,w)=\prod_{i=1}^{k-1}\pi(x_i,x_{i+1})=\prod_{i=1}^{l-1}\pi(x_i,x_{i+1})\prod_{i=l}^{k-1}\pi(x_i,x_{i+1})=\pi(u,v)\pi(v,w).
		\end{align*}
		
		Now we construct $\kp:X^3_o\to\I^3(X,R)$ satisfying \cref{cor:aut-param}\cref{kp-aut-props}. Define $\kp(x,x,y)=c(e_{xyy}-e_{xxy})$, $\kp(x,y,y)=b(e_{xxy}-e_{xyy})$ and $\kp(u,u,v)=\kp(u,v,v)=0$ for any ordinary cover $u\ld v$ distinct from $(x,y)$. Given an arbitrary $(u,v,w)\in X^3_o$, there are unique $u=x_1\ld x_2\ld\dots\ld x_l=v\ld\dots\ld x_k=w$. Then set
		\begin{align*}
			\kp(u,v,w):=\Ll_u\Rr_w\Biggl(&\sum_{i=1}^{l-1}\pi(u,x_i)\pi(x_{i+1},w)\kp(x_i,x_{i+1},x_{i+1})\\
			&+\sum_{i=l}^{k-1}\pi(u,x_i)\pi(x_{i+1},w)\kp(x_i,x_i,x_{i+1})\Biggr)
		\end{align*}
		(here and below we set $\pi(p,p):=1$ for all $p\in X$ to uniformize the formulas). The above sum is well-defined because $x_i\ld x_{i+1}$ is an ordinary cover for all $1\le i\le k-1$, and all the pairs $p<q$ in $[u,w]$ are ordinary, so that $\pi(u,x_i)$ and $\pi(x_{i+1},w)$ are defined. For $u\ld w$ this gives the values above, and $\kp(u,v,w)\in\K_{uw}$, because $\Ll_u\Rr_w$ preserves the weight. Let us prove
		\begin{align*}
			\kp(u,p,w)=\pi(v,w)\Rr_w(\kp(u,p,v))+\pi(u,v)\Ll_u(\kp(v,v,w))
		\end{align*}
		for all $u<v<w$ and $u\le p\le v$. Let $1\le m\le l$ such that $p=x_m$. Then, using $\pi(x_{i+1},v)\pi(v,w)=\pi(x_{i+1},w)$ and $\pi(u,v)\pi(v,x_i)=\pi(u,x_i)$, together with \cref{L-and-R-relations}, we have
		\begin{align*}
			\pi(v,w)\Rr_w(\kp(u,p,v))&=\pi(v,w)\Rr_w\Ll_u\Rr_v\Biggl(\sum_{i=1}^{m-1}\pi(u,x_i)\pi(x_{i+1},v)\kp(x_i,x_{i+1},x_{i+1})\\
			&\qquad\qquad\qquad+\sum_{i=m}^{l-1}\pi(u,x_i)\pi(x_{i+1},v)\kp(x_i,x_i,x_{i+1})\Biggr)\\
			&=\Ll_u\Rr_w\Biggl(\sum_{i=1}^{m-1}\pi(u,x_i)\pi(x_{i+1},w)\kp(x_i,x_{i+1},x_{i+1})\\
			&\qquad\qquad+\sum_{i=m}^{l-1}\pi(u,x_i)\pi(x_{i+1},w)\kp(x_i,x_i,x_{i+1})\Biggr)
		\end{align*}
		and
		\begin{align*}
			\pi(u,v)\Ll_u(\kp(v,v,w))&=\pi(u,v)\Ll_u\Ll_v\Rr_w\Biggl(\sum_{i=l}^{k-1}\pi(v,x_i)\pi(x_{i+1},w)\kp(x_i,x_i,x_{i+1})\Biggr)\\
			&=\Ll_u\Rr_w\Biggl(\sum_{i=l}^{k-1}\pi(u,x_i)\pi(x_{i+1},w)\kp(x_i,x_i,x_{i+1})\Biggr),
		\end{align*}
		whence
		\begin{align*}
			&\pi(v,w)\Rr_w(\kp(u,p,v))+\pi(u,v)\Ll_u(\kp(v,v,w))\\
			&\qquad=\Ll_u\Rr_w\Bigl(\sum_{i=1}^{m-1}\pi(u,x_i)\pi(x_{i+1},w)\kp(x_i,x_{i+1},x_{i+1})\\
			&\qquad\qquad\qquad+\sum_{i=m}^{k-1}\pi(u,x_i)\pi(x_{i+1},w)\kp(x_i,x_i,x_{i+1})\Bigr)\\
			&\qquad=\kp(u,p,w).
		\end{align*}
		Similarly, 
		\begin{align*}
			\kp(u,q,w)=\pi(v,w)\Rr_w(\kp(u,v,v))+\pi(u,v)\Ll_u(\kp(v,q,w))
		\end{align*}
		for all $u<v<w$ and $v\le q\le w$. Hence, $\kp$ satisfies \cref{kp-K1-aut,kp-K2-aut}.
		
		It remains to check the bijectivity condition of \cref{cor:aut-param}\cref{kp-aut-props}. Take $(u,w)\in X^2_o$ and let $u=x_1<\dots<x_k=w$ be all the elements of the chain $[u,w]$. Put $d_i=e_{ux_{i+1}w}-e_{ux_iw}$, so that $\Ll_u\Rr_w(e_{x_ix_{i+1}x_{i+1}}-e_{x_ix_ix_{i+1}})=d_i$ for all $1\le i<k$. Then $\{d_i\}_{i=1}^{k-1}$ is a basis of $\K_{uw}$ and $e_{ux_jw}=e_{uuw}+\sum_{i=1}^{j-1}d_i$. Write $\kp(x_i,x_{i+1},x_{i+1})=p_i(e_{x_ix_{i+1}x_{i+1}}-e_{x_ix_ix_{i+1}})$ and $\kp(x_i,x_i,x_{i+1})=q_i(e_{x_ix_{i+1}x_{i+1}}-e_{x_ix_ix_{i+1}})$. By the definition of $\kp$, the elements $\kp(u,x_{j+1},w)$ and $\kp(u,x_j,w)$ differ only in the $j$-th term of the sums, and then the map $\Theta_{uw}\colon\B_{uw}\to\B_{uw}$, $e_{uvw}\mapsto\pi(u,w)e_{uvw}+\kp(u,v,w)$, satisfies
		\begin{align*}
			\Theta_{uw}(d_j)&=\pi(u,w)d_j+\kp(u,x_{j+1},w)-\kp(u,x_j,w)\\
			&=\bigl(\pi(u,w)+\pi(u,x_j)\pi(x_{j+1},w)(p_j-q_j)\bigr)d_j\\
			&=\pi(u,x_j)\mu_j\pi(x_{j+1},w)d_j,
		\end{align*}
		where $\mu_j=\pi(x_j,x_{j+1})+p_j-q_j$. Note that $\mu_j=a+c-b-c=a-b\in R^*$ if $(x_j,x_{j+1})=(x,y)$, and $\mu_j=1$ otherwise. Thus, $\Theta_{uw}$ is bijective on $\K_{uw}$. Since $\om_{uw}(\Theta_{uw}(e_{uuw}))=\pi(u,w)\in R^*$ and $\B_{uw}=Re_{uuw}\oplus\K_{uw}$, it follows that $\Theta_{uw}$ is bijective on $\B_{uw}$. Indeed, if $\Theta_{uw}(re_{uuw}+f)=0$ with $f\in\K_{uw}$, then applying $\om_{uw}$ we get $r\pi(u,w)=0$, so $r=0$ and $f=0$. Furthermore, for any $g\in\B_{uw}$ we have $g-\pi(u,w)\m\om_{uw}(g)\Theta_{uw}(e_{uuw})\in\K_{uw}=\Theta_{uw}(\K_{uw})$.
		
		Let $\Phi\in\wtl\Aut(\I^3(X,R))$ be the automorphism corresponding to the triple $(\pi,\kp,\tau)$ as in \cref{cor:aut-param}, where $\tau(x',y')=\sm1001$ for all $(x',y')\in X^2_i$. By \cref{Phi(e_xyz)=pi(x_z)e_xyz+kp(x_y_z)} we have
		\begin{align*}
			\Phi(e_{xxy})&=\pi(x,y)e_{xxy}+\kp(x,x,y)=(a+c)e_{xxy}+c(e_{xyy}-e_{xxy})=ae_{xxy}+ce_{xyy},\\
			\Phi(e_{xyy})&=\pi(x,y)e_{xyy}+\kp(x,y,y)=(a+c)e_{xyy}+b(e_{xxy}-e_{xyy})\\
			&=be_{xxy}+(a+c-b)e_{xyy}=be_{xxy}+de_{xyy},
		\end{align*}
		where the last equality is due to $A\in B_2(R)$. This shows that the matrix of $\Phi|_{\B_{xy}}$ with respect to $\{e_{xxy},e_{xyy}\}$ is $A$. Furthermore, by the construction $\Phi(e_{uuv})=e_{uuv}$ and $\Phi(e_{uvv})=e_{uvv}$, i.e. $\Phi|_{\B_{uv}}=\id$, for any cover $(u,v)\ne (x,y)$.
	\end{proof}
	
	\begin{thrm}\label{wtl-Aut(Inc^3)-decomp}
		Let $R$ be a commutative ring and $X$ a finite poset such that any interval $[x,y]\sst X$ is a chain. Then there is an isomorphism of groups:
		\begin{align}\label{wtl-Aut(Inc^3)-cong-prod}
			\wtl\Aut(\I^3(X,R))\cong\left(\prod_{x\ld y\text{ in }X^2_o}B_2(R)^*\right)\times\left(\prod_{x\ld y\text{ in }X^2_i}\mathrm{GL}_2(R)\right).
		\end{align}
		In particular, if $R$ is finite, then
		\begin{align*}
			|\wtl\Aut(\I^3(X,R))|=\left(|R^*|^2|R|\right)^{|X^2_\ld\cap X^2_o|}|\mathrm{GL}_2(R)|^{|X^2_i|}.
		\end{align*}
	\end{thrm}
	\begin{proof}
		Let $\Phi\in \wtl\Aut(\I^3(X,R))$. For each $x\ld y$, let $A_{xy}\in \mathrm{GL}_2(R)$ be the matrix of $\Phi|_{\B_{xy}}$ with respect to $\{e_{xxy},e_{xyy}\}$ (it is invertible by \cref{Phi(B_xy)=B_xy-and-Phi(K_xy)=K_xy}). If $(x,y)\in X^2_o$, then $A_{xy}\in B_2(R)^*$ by \cref{A_xy-in-B_2(R)-aut}. Fixing an ordering on $X^2_\ld$ in a suitable way, we may define a map
		\begin{align*}
			\mathcal{F}:\wtl\Aut(\I^3(X,R))\to\left(\prod_{x\ld y\text{ in }X^2_o}B_2(R)^*\right)\times\left(\prod_{x\ld y\text{ in }X^2_i}\mathrm{GL}_2(R)\right)
		\end{align*}
		sending $\Phi$ to $(A_{xy})_{x\ld y}$. It is clear that $\mathcal{F}$ is a group homomorphism, because $\Phi(\B_{xy})=\B_{xy}$ for all $\Phi\in\wtl\Aut(\I^3(X,R))$ by \cref{Phi(B_xy)=B_xy-and-Phi(K_xy)=K_xy}, so that the matrix of $(\Phi\circ\Psi)|_{\B_{xy}}$ is the product of the matrices of $\Phi|_{\B_{xy}}$ and $\Psi|_{\B_{xy}}$. It is injective, because each $\Phi\in \Aut(\I^3(X,R))$ is uniquely determined by its values on the generators $\{e_x\mid x\in X\}\cup\left(\bigcup_{x\ld y}\{e_{xxy},e_{xyy}\}\right)$ of $\I^3(X,R)$. Given $(A_{xy})_{x\ld y}$, let $\Phi_{xy}\in\wtl\Aut(\I^3(X,R))$ be given by \cref{from-A-in-B_2(R)-to-wtl-Aut}, whenever $(x,y)\in X^2_o$, or by \cref{prop:universal-aut}\cref{from-A-in-GL_2(R)-to-wtl-Aut}, whenever $(x,y)\in X^2_i$. Since $\mathcal{F}(\Phi_{xy})$ has $A_{xy}$ at the position $(x,y)$ and the identity matrices at all the other positions, we get $\mathcal{F}\left(\prod_{x\ld y}\Phi_{xy}\right)=(A_{xy})_{x\ld y}$, showing that $\mathcal{F}$ is also surjective.
		
		For the last claim, observe that $A=\sm abcd\in B_2(R)$ is determined by $(a+c,a,b)\in R^3$ and $A\in B_2(R)^*$ if and only if $a+c\in R^*$ and $a-b\in R^*$. So $|B_2(R)^*|=|R^*|\cdot|R|\cdot|R^*|$.
	\end{proof}
	
	\section{Examples}\label{sec-examples}
	
	%In the examples below, the statements about automorphisms concern the group $\wtl\Aut(\I^3(X,R))$ of \cref{cor:aut-param} and are for a commutative ring $R$; the statements about derivations are the original ones.
	
	\begin{exm}
		Let $X$ be a finite chain with $|X|>1$.
		\begin{enumerate}
			\item If $|X|=2$, then $\wtl\Der(\I^3(X,R))\cong M_2(R)$ and $\wtl\Aut(\I^3(X,R))\cong\mathrm{GL}_2(R)$.
			\item If $|X|=n>2$, then $\wtl\Der(\I^3(X,R))\cong B_2(R)^{\oplus (n-1)}$ and $\wtl\Aut(\I^3(X,R))\cong\bigl(B_2(R)^*\bigr)^{n-1}$.
		\end{enumerate}
	\end{exm}
	\begin{proof}
		If $|X|=2$, then there is only one cover, and it is isolated. If $|X|=n>2$, then there are $n-1$ covers, all of which are ordinary. It remains to apply \cref{wtl-Der(Inc^3)-cong-oplus,wtl-Aut(Inc^3)-cong-prod}, since all the intervals of a chain are chains.
	\end{proof}
	
	\begin{exm}
		Let $X$ be a finite poset of length $1$. Then
		\begin{align*}
			\wtl\Der(\I^3(X,R))\cong\bigoplus_{x<y} M_2(R)\qquad\text{and}\qquad\wtl\Aut(\I^3(X,R))\cong\prod_{x<y}\mathrm{GL}_2(R).
		\end{align*}
	\end{exm}
	\begin{proof}
		Any nontrivial interval in $X$ is an isolated cover, so all the intervals of $X$ are chains and $X^2_o=\emptyset$. Now apply \cref{wtl-Der(Inc^3)-cong-oplus,wtl-Aut(Inc^3)-cong-prod}.
	\end{proof}
	
	\begin{exm}
		Let $X=\{1,2,3,4\}$ with the following Hasse diagram.
		\begin{center}
			\begin{tikzpicture}
				\draw  (0,0)-- (-0.75,0.75);
				\draw  (0,0)-- (0.75,0.75);
				\draw  (-0.75,0.75)--(-1.5,1.5);
				\draw [fill=black] (-0.75,0.75) circle (0.05);
				\draw  (-0.75,0.5) node {$2$};
				\draw [fill=black] (0.75,0.75) circle (0.05);
				\draw  (0.75,0.5) node {$4$};
				\draw [fill=black] (0,0) circle (0.05);
				\draw  (0,-0.25) node {$1$};
				\draw [fill=black] (-1.5,1.5) circle (0.05);
				\draw  (-1.5,1.25) node {$3$};
			\end{tikzpicture}
		\end{center}
		Then $\wtl\Der(\I^3(X,R))\cong B_2(R)^{\oplus 2}\oplus M_2(R)$ and $\wtl\Aut(\I^3(X,R))\cong\bigl(B_2(R)^*\bigr)^2\times\mathrm{GL}_2(R)$.
	\end{exm}
	\begin{proof}
		The intervals of $X$ are chains, the covers are $1\ld 2$, $2\ld 3$ (both ordinary) and $1\ld 4$ (isolated). Apply \cref{wtl-Der(Inc^3)-cong-oplus,wtl-Aut(Inc^3)-cong-prod}.
	\end{proof}
	
	\begin{exm}
		Let $X=\{1,2,3,4\}$ with the following Hasse diagram.
		\begin{center}
			\begin{tikzpicture}
				\draw (0.75,0)-- (0.75,0.75);
				\draw (0.75,0.75)-- (0,1.5);
				\draw (0.75,0.75)-- (1.5,1.5);
				\draw [fill=black] (0.75,0.75) circle (0.05);
				\draw (0.75,-0.25) node {$1$};
				\draw [fill=black] (0.75,0) circle (0.05);
				\draw (0.75,1) node {$2$};
				\draw [fill=black] (0,1.5) circle (0.05);
				\draw (0,1.75) node {$3$};
				\draw [fill=black] (1.5,1.5) circle (0.05);
				\draw (1.5,1.75) node {$4$};
			\end{tikzpicture}
		\end{center}
		Then $\wtl\Der(\I^3(X,R))\cong B_2(R)^{\oplus 3}$ and $\wtl\Aut(\I^3(X,R))\cong\bigl(B_2(R)^*\bigr)^3$.
	\end{exm}
	\begin{proof}
		The intervals of $X$ are chains, the covers are $1\ld 2$, $2\ld 3$ and $2\ld 4$, all of them are ordinary. Apply \cref{wtl-Der(Inc^3)-cong-oplus,wtl-Aut(Inc^3)-cong-prod}.
	\end{proof}
	
	\begin{exm}
		Let $X=\{1,2,3,4\}$ with the following Hasse diagram.
		\begin{center}
			\begin{tikzpicture}
				\draw  (0,0)-- (-0.75,0.75);
				\draw  (0,0)-- (0.75,0.75);
				\draw  (-0.75,0.75)--(0,1.5);
				\draw  (0.75,0.75)--(0,1.5);
				\draw [fill=black] (-0.75,0.75) circle (0.05);
				\draw  (-1,0.75) node {$2$};
				\draw [fill=black] (0.75,0.75) circle (0.05);
				\draw  (1,0.75) node {$3$};
				\draw [fill=black] (0,0) circle (0.05);
				\draw  (0,-0.25) node {$1$};
				\draw [fill=black] (0,1.5) circle (0.05);
				\draw  (0,1.75) node {$4$};
			\end{tikzpicture}
		\end{center}
		Then each $\Dl\in\wtl\Der(\I^3(X,R))$ can be uniquely written as $\Dl_\sg+a\Dl_1+b\Dl_2$, where $\Dl_\sg$, $\Dl_1$ and $\Dl_2$ are from \cref{prop:universal}. Consequently, $\wtl\Der(\I^3(X,R))$ is a free $R$-module of rank $5$. Moreover, each $\Phi\in\wtl\Aut(\I^3(X,R))$ can be uniquely written as $\Phi_\pi\circ \Phi_{s,t}$, where $\Phi_\pi$ and $\Phi_{s,t}$ are from \cref{prop:universal-aut}, i.e. $\pi\colon X^2_o\to R^*$ is multiplicative, $s,t\in R$ and $1-s+t\in R^*$. Consequently, $\wtl\Aut(\I^3(X,R))\cong(R^*)^3\times\mathrm{Aff}_1(R)$, where $\mathrm{Aff}_1(R)$ is the group of affine maps $r\mapsto ur+v$ of $R$ with $u\in R^*$ and $v\in R$. In particular, if $R$ is finite, then $|\wtl\Aut(\I^3(X,R))|=|R^*|^4|R|$.
	\end{exm}
	\begin{proof}
		The interval $[1,4]$ is not a chain, so we are going to use \cref{cor:der-param}. Each $\Dl\in\wtl\Der(\I^3(X,R))$ corresponds to a unique triple $(\sg,\kp,\tau)$ as in \cref{cor:der-param}. Then $\Dl$ uniquely decomposes as $\Dl=\Dl_\sg+\Dl'$, where $\Dl'\in\wtl\Der(\I^3(X,R))$ with $\Dl'(e_{xyz})\in\K_{xz}$ for all $(x,y,z)\in X^3_o$. The map $\sg$ is completely determined by its values on the covers $(1,2)$, $(1,3)$, $(2,4)$ and $(3,4)$ subject to the relation $\sg(1,2)+\sg(2,4)=\sg(1,3)+\sg(3,4)$ (which is $\sg(1,4)$), so the $R$-submodule of $\wtl\Der(\I^3(X,R))$ consisting of derivations of the form $\Dl_\sg$ is free of rank $3$. Now, $\Dl'(e_{xyz})=\kp(x,y,z)$, which is completely determined by its values on $(x,x,y)$ and $(x,y,y)$ with $x\ld y$, subject to the relations coming from \cref{kp-K1,kp-K2}:
		\begin{align*}
			\Rr_4(\kp(1,1,2))+\Ll_1(\kp(2,2,4))&=\Rr_4(\kp(1,1,3))+\Ll_1(\kp(3,3,4))&\text{(which is $\kp(1,1,4)$),}\\ 
			\Rr_4(\kp(1,2,2))+\Ll_1(\kp(2,4,4))&=\Rr_4(\kp(1,3,3))+\Ll_1(\kp(3,4,4))&\text{(which is $\kp(1,4,4)$).}
		\end{align*}
		Observe that $\K_{xy}=\Span_R\{e_{xyy}-e_{xxy}\}$ for all $x\ld y$, so there are $a_{xy},b_{xy}\in R$ such that $\kp(x,x,y)=a_{xy}(e_{xyy}-e_{xxy})$ and $\kp(x,y,y)=b_{xy}(e_{xyy}-e_{xxy})$ for all $x\ld y$. Then the relations take the form:
		\begin{align*}
			a_{12}(e_{124}-e_{114})+a_{24}(e_{144}-e_{124})&=a_{13}(e_{134}-e_{114})+a_{34}(e_{144}-e_{134}),\\
			b_{12}(e_{124}-e_{114})+b_{24}(e_{144}-e_{124})&=b_{13}(e_{134}-e_{114})+b_{34}(e_{144}-e_{134}),
		\end{align*}
		i.e. there are $a,b\in R$ such that $a_{xy}=a$ and $b_{xy}=b$ for all $x\ld y$. It follows from \cref{kp-K1,kp-K2} that
		\begin{align*}
			\kp(1,2,4)&=\Rr_4(\kp(1,2,2))+\Ll_1(\kp(2,2,4))=b(e_{124}-e_{114})+a(e_{144}-e_{124}),\\
			\kp(1,3,4)&=\Rr_4(\kp(1,3,3))+\Ll_1(\kp(3,3,4))=b(e_{134}-e_{114})+a(e_{144}-e_{134}).
		\end{align*}
		Hence, $\Dl'=a\Dl_1+b\Dl_2$, so $\Dl=\Dl_\sg+a\Dl_1+b\Dl_2$. The coefficients $a$ and $b$ are unique, because $a=\Dl(e_{112})(1,2,2)$ and $b=-\Dl(e_{122})(1,1,2)$.
		
		Now we turn to automorphisms. Each $\Phi\in\wtl\Aut(\I^3(X,R))$ corresponds to a unique triple $(\pi,\kp,\tau)$ as in \cref{cor:aut-param}, where $\tau$ is the empty map, because $X^2_i=\emptyset$. The map $\pi$ is completely determined by its values on the covers $(1,2)$, $(1,3)$, $(2,4)$ and $(3,4)$ subject to the relation $\pi(1,2)\pi(2,4)=\pi(1,3)\pi(3,4)$ (which is $\pi(1,4)$), so $\pi\mapsto(\pi(1,2),\pi(1,3),\pi(2,4))$ is an isomorphism from the group of all such $\pi$ (with the pointwise product) onto $(R^*)^3$. Since $\Phi_\pi\circ\Phi_{\pi'}=\Phi_{\pi\pi'}$, the automorphisms $\Phi_\pi$ form a subgroup isomorphic to $(R^*)^3$. Now, put $\kp'(x,y,z)=\pi(x,z)\m\kp(x,y,z)\in\K_{xz}$ for all $(x,y,z)\in X^3_o$. Dividing \cref{kp-K1-aut,kp-K2-aut} by $\pi(x,z)=\pi(x,y)\pi(y,z)$, we obtain
		\begin{align*}
			\kp'(x,u,z)&=\Rr_z(\kp'(x,u,y))+\Ll_x(\kp'(y,y,z)),&&\text{for all }x<y<z\text{ and }x\le u\le y,\\
			\kp'(x,v,z)&=\Rr_z(\kp'(x,y,y))+\Ll_x(\kp'(y,v,z)),&&\text{for all }x<y<z\text{ and }y\le v\le z,
		\end{align*}
		i.e. $\kp'$ satisfies \cref{kp-K1,kp-K2}. Hence, the above argument applies to $\kp'$ and gives $s,t\in R$ such that $\kp'(x,y,z)=s\Dl_1(e_{xyz})+t\Dl_2(e_{xyz})$ for all $(x,y,z)\in X^3_o$. By \cref{Phi(e_xyz)=pi(x_z)e_xyz+kp(x_y_z)}, 
		\begin{align*}
			\Phi(e_{xyz})=\pi(x,z)\bigl(e_{xyz}+\kp'(x,y,z)\bigr)=\pi(x,z)\Phi_{s,t}(e_{xyz})=\Phi_\pi(\Phi_{s,t}(e_{xyz}))
		\end{align*}
		for all $(x,y,z)\in X^3_o$, because $\Phi_{s,t}(e_{xyz})\in\B_{xz}$ and $\Phi_\pi$ acts on $\B_{xz}$ as the multiplication by $\pi(x,z)$. Since also $\Phi(e_x)=e_x=\Phi_\pi(\Phi_{s,t}(e_x))$, we get $\Phi=\Phi_\pi\circ \Phi_{s,t}$. Then $\Phi_{s,t}=\Phi\m_\pi\circ\Phi\in\wtl\Aut(\I^3(X,R))$, so $\Phi_{s,t}|_{\B_{12}}$ is bijective by \cref{Phi(B_xy)=B_xy-and-Phi(K_xy)=K_xy}. Its matrix with respect to $\{e_{112},e_{122}\}$ is $\sm{1-s}{-t}{s}{1+t}$, of determinant $1-s+t$, so $1-s+t\in R^*$. Conversely, $\Phi_\pi\circ \Phi_{s,t}\in\wtl\Aut(\I^3(X,R))$ for all such $\pi,s,t$ by \cref{prop:universal-aut}. The triple $(\pi,s,t)$ is unique, because $\pi=\pi_\Phi$ as in the proof of \cref{cor:aut-param}, $s=\pi(1,2)\m\Phi(e_{112})(1,2,2)$ and $t=-\pi(1,2)\m\Phi(e_{122})(1,1,2)$.
		
		Finally, $\Phi_\pi$ commutes with $\Phi_{s,t}$, because $\Phi_{s,t}$ is $R$-linear and $\Phi_\pi$ acts on each $\B_{xz}$ as a scalar. A direct check on the basis elements $e_{xyz}$ gives $\Dl_1^2=-\Dl_1$, $\Dl_1\Dl_2=-\Dl_2$, $\Dl_2\Dl_1=\Dl_1$ and $\Dl_2^2=\Dl_2$ (for instance, $\Dl_1\Dl_2(e_{xyz})=(e_{xzz}-e_{xyz})-(e_{xzz}-e_{xxz})=-\Dl_2(e_{xyz})$). It follows that
		\begin{align*}
			\Phi_{s,t}\Phi_{s',t'}=\Phi_{s+ps',\,t+pt'},\qquad \text{where } p=1-s+t.
		\end{align*}
		Since $1-(s+ps')+(t+pt')=pp'$ with $p'=1-s'+t'$, the map $\Phi_{s,t}\mapsto(r\mapsto(1-s+t)r+s)$ is an isomorphism from the group $\{\Phi_{s,t}\mid 1-s+t\in R^*\}$ onto $\mathrm{Aff}_1(R)$. Therefore $\wtl\Aut(\I^3(X,R))=\{\Phi_\pi\}\times\{\Phi_{s,t}\}\cong(R^*)^3\times\mathrm{Aff}_1(R)$. If $R$ is finite, then $|\mathrm{Aff}_1(R)|=|R^*||R|$, which gives the order.
	\end{proof}
	
\section*{Declaration of AI Use}

The authors used no AI tools to write the first version of this paper, which contained the main results of \cref{sec-units,sec-idempotents,sec-Der(I^d),sec-Aut(I^d),sec-Der-chains,sec-Aut-chains} in their present form. Subsequently,
Aristotle (Harmonic) was used to simplify and generalize the proofs of \cref{sec-Der-chains,sec-Aut-chains}, resulting in new \cref{sec-wtl-Aut(I^3),sec-wtl-Der(I^3)}. The authors then completely rewrote the proofs of \cref{sec-wtl-Der(I^3)} in natural language and used Claude (Anthropic) to assist in writing the analogous proofs of \cref{sec-wtl-Aut(I^3)}. Finally, ChatGPT (OpenAI) assisted in writing the introduction and abstract and Claude (Anthropic) helped to revise the final text.

\section*{Acknowledgements}

This research was partially supported by the Coordena\c{c}\~{a}o de Aperfei\c coamento de Pessoal de N\'ivel Superior -- Brasil (CAPES) --  Finance Code 001.

	\bibliography{bibl}{}
	\bibliographystyle{acm}
\end{document}